\documentclass[11pt]{article}
\usepackage[T1]{fontenc}
\usepackage[utf8]{inputenc}
\usepackage{lmodern}
\usepackage[a4paper,margin=1in]{geometry}
\usepackage{microtype}
\usepackage{amsmath,amssymb,amsfonts,amsthm,bm,mathtools,mathrsfs}
\usepackage{enumitem}
\usepackage{array,booktabs}
\usepackage{xcolor,xurl}
\usepackage{tikz}
\usepackage{float}
\usepackage{caption}
\usepackage[colorlinks=true,linkcolor=blue,citecolor=blue,urlcolor=blue]{hyperref}
\hypersetup{pdftitle={High-Order Regularity for Second-Order Hyperbolic PVIDEs with Multiple Weakly Singular Kernels},pdfauthor={Zhenyang Zhong and Hui Liang}}
\newcommand{\equationlabelalias}[1]{\csname ltx@label\endcsname{#1}}
\setlist{itemsep=0.2em,topsep=0.3em,leftmargin=2em}
\numberwithin{equation}{section}
\allowdisplaybreaks[3]
\theoremstyle{plain}
\newtheorem{theorem}{Theorem}[section]
\newtheorem{lemma}[theorem]{Lemma}
\newtheorem{proposition}[theorem]{Proposition}

\theoremstyle{definition}
\newtheorem{definition}[theorem]{Definition}
\theoremstyle{remark}
\newtheorem{assumption}[theorem]{Assumption}
\newtheorem{remark}[theorem]{Remark}
\newcommand{\R}{\mathbb R}
\newcommand{\N}{\mathbb N}
\newcommand{\dd}{\mathrm d}
\newcommand{\e}{\mathrm e}
\newcommand{\curl}{\operatorname{curl}}
\newcommand{\Div}{\operatorname{div}}
\newcommand{\HH}{\mathbb H}
\newcommand{\Mcal}{\mathscr M}
\newcommand{\Xcal}{\mathscr X}
\newenvironment{keywords}{\par\vspace{0.5em}\noindent\textbf{Keywords.}\ }{\par\vspace{0.5em}}
\title{High-Order Regularity for Second-Order Hyperbolic PVIDEs with Multiple Weakly Singular Kernels}
\author{Zhenyang Zhong\textsuperscript{1} \and Hui Liang\textsuperscript{1,2,*}}
\date{}
\begin{document}
\maketitle
\begin{center}
\small
\textsuperscript{1}School of Science, Harbin Institute of Technology, Shenzhen, China\par
\textsuperscript{2}Guangdong Provincial Key Laboratory of Mathematical Foundations for Artificial Intelligence, China\par
\smallskip
\texttt{zhongzhenyang8.20@foxmail.com}\quad
\textsuperscript{*}Corresponding author: \texttt{lianghui@hit.edu.cn}
\end{center}
\begin{abstract}
This paper investigates the high-order regularity of a class of second-order hyperbolic partial Volterra integro-differential equations (PVIDEs) with multiple weakly singular kernels.
We first establish the well-posedness of weak and strong solutions by semigroup methods and show that the original energy functional is nonincreasing along solutions.
To address the fact that the spatial operators in the equation do not commute in general, we introduce a Hilbert scale generated by a positive self-adjoint operator with compact inverse, together with a common eigenspace invariance condition. Under this condition, the properties of all spatial operators can be characterized within this Hilbert scale.
Using the spectral Galerkin method, we prove that the solution preserves the spatial regularity of the initial data in the corresponding Hilbert scale.
Furthermore, Vainikko spaces are extended to spaces of Banach-space-valued functions to describe the singular behavior of time derivatives of arbitrary order, including both logarithmic and algebraic singularities.
Combining this framework with high-order derivative estimates for weakly singular convolutions, estimates for the high-order time derivatives of strong solutions are derived in the Hilbert scale norms, and their singular behavior near the initial time is precisely characterized. Finally, the developed theory is applied to three classes of one-dimensional Timoshenko beam equations, a two-dimensional viscoelastic plate equation, and a three-dimensional Maxwell system in a Cole--Cole dispersive medium.
\end{abstract}
\par\medskip

\section{Introduction}\label{wp:sec:intro}
Let $\mathbb H$ and $\mathbb V$ be real Hilbert spaces such that $\mathbb V$ is continuously and densely embedded in $\mathbb H$.
Let $\mathfrak m$ be a continuous symmetric bilinear form on $\mathbb H$ whose induced norm $\|\cdot\|_{\mathfrak m}:=\mathfrak m(\cdot,\cdot)^{1/2}$ is equivalent to $\|\cdot\|_{\mathbb H}$.
For an integer $K\ge1$, let $\mathfrak a_0,\ldots,\mathfrak a_K$ be continuous, symmetric, nonnegative bilinear forms on $\mathbb V$ satisfying
\begin{equation}\label{wp:eq:forms-sum}\equationlabelalias{wp:ass:forms}
\mathfrak a:=\mathfrak a_0+\sum_{\nu=1}^{K}\mathfrak a_\nu,\qquad
c_{\mathfrak a}\|v\|_{\mathbb V}^2\le\mathfrak a(v,v)\le C_{\mathfrak a}\|v\|_{\mathbb V}^2
\quad(v\in \mathbb V),
\end{equation}
where $c_{\mathfrak a},C_{\mathfrak a}>0$.
For a given final time $T>0$, we consider the second-order PVIDE in $\mathbb H$:
\begin{equation}\label{eq:abstract-pvide-operator}\equationlabelalias{wp:eq:strong-equation}
\left\{
\begin{aligned}
&u''(t)+\mathcal A_{\mathbb H}u(t)
-\sum_{\nu=1}^{K}\int_0^t g_\nu(t-s)\mathcal A_{\nu,\mathbb H}u(s)\,\dd s=0,
\qquad 0<t\le T,\\
&u(0)=u_0,\qquad u'(0)=u_1.
\end{aligned}
\right.
\end{equation}
Here, $\mathcal A_{\mathbb H}$ and $\mathcal A_{\nu,\mathbb H}$ are the operators associated with $\mathfrak a$ and $\mathfrak a_\nu$, respectively, in the Hilbert space $(\mathbb H,\mathfrak m)$ (see \cite[Definition~1.21]{Ouhabaz2005}). For example, $\mathcal A_{\mathbb H}$ is defined by
\begin{equation}\label{wp:eq:H-realization}
\begin{aligned}
D(\mathcal A_{\mathbb H})
:=\{z\in \mathbb V:\exists \, f\in \mathbb H,\
       \mathfrak a(z,w)=\mathfrak m(f,w)\ \forall w\in \mathbb V\},\
\mathcal A_{\mathbb H} z:=f,\ z\in D(\mathcal A_{\mathbb H}).
\end{aligned}
\end{equation}
The density of $\mathbb V$ in $\mathbb H$ ensures that $f$ is unique. Replacing $\mathfrak a$ by $\mathfrak a_\nu$ gives $D(\mathcal A_{\nu,\mathbb H})$ and $\mathcal A_{\nu,\mathbb H}$ for $\nu=1,\ldots,K$.

For each $\nu=1,\ldots,K$, the kernel $g_\nu:(0,\infty)\to(0,\infty)$ is assumed to be nonincreasing and to belong to $L^1(0,\infty)$; the value $g_\nu(0+)=+\infty$ is allowed. We define the auxiliary bilinear form $\mathfrak a_\infty$ and assume that it is coercive:
\begin{equation}\label{wp:eq:residual-coercivity}\equationlabelalias{wp:ass:kernel-base}
 \mathfrak a_\infty:=\mathfrak a
       -\sum_{\nu=1}^{K}\|g_\nu\|_{L^1(0,\infty)}\mathfrak a_\nu,\quad
 \mathfrak a_\infty(v,v)\ge c_\infty\|v\|_{\mathbb V}^2,\quad v\in \mathbb V .
\end{equation}

Suppose that \eqref{eq:abstract-pvide-operator} has a sufficiently smooth solution $u$. The sum of the kinetic energy $\tfrac12\|u'(t)\|_{\mathfrak m}^2$ and the instantaneous elastic energy $\tfrac12\mathfrak a(u(t),u(t))$ is the mechanical energy. Its rate of change generally has no definite sign, so this energy alone does not yield a dissipation law.
Set $G_\nu(t):=\int_0^t g_\nu(s)\,\dd s$ for $\nu=1,\ldots,K$.
For $u\in C([0,T];\mathbb V)\cap C^1([0,T];\mathbb H)$, we define the original energy functional by
\begin{equation}\label{wp:eq:original-energy}
\begin{aligned}
\mathcal H(u)(t):={}&\frac12\|u'(t)\|_{\mathfrak m}^2+\tfrac12\mathfrak a(u(t),u(t))
-\frac12\sum_{\nu=1}^{K}G_\nu(t)\mathfrak a_\nu(u(t),u(t))\\
&+\frac12\sum_{\nu=1}^{K}\int_0^t g_\nu(t-s)\mathfrak a_\nu(u(t)-u(s),u(t)-u(s))\,\dd s.
\end{aligned}
\end{equation}
Since $0\le G_\nu(t)\le\|g_\nu\|_{L^1(0,\infty)}$ and $\mathfrak a_\nu$ is nonnegative, \eqref{wp:eq:residual-coercivity} gives
\begin{equation}\label{wp:eq:coercivity}
\mathcal H(u)(t)\ge\tfrac12\|u'(t)\|_{\mathfrak m}^2+\tfrac12c_\infty\|u(t)\|_{\mathbb V}^2.
\end{equation}
Thus, the coercivity of $\mathfrak a_\infty$ ensures that $\mathcal H(u)(t)$ is nonnegative.
We shall use a strongly continuous contraction semigroup to prove that this energy is nonincreasing along solutions of \eqref{eq:abstract-pvide-operator}. The resulting continuous dissipation law provides an energy inequality to be preserved by time discretizations.

Equation~\eqref{eq:abstract-pvide-operator} provides a unified description of wave propagation and evolution in media with memory. The response of such a medium depends on both the current state of the physical field and its history. This hereditary effect can be represented by a constitutive relation involving a Volterra convolution in time. Substituting this relation into the balance laws or field equations naturally leads to a second-order evolution equation of the form \eqref{eq:abstract-pvide-operator}.
For a viscoelastic beam, combining the stress--strain constitutive relation with the momentum balance equations gives the Timoshenko beam equations (see \cite[Eqs.~(2.12), (2.14)--(2.15)]{Alves2019}), which describe mechanical wave propagation and energy dissipation in the beam.
For a viscoelastic thin plate, combining the constitutive relation between bending moments and curvatures with the plate balance equation yields a viscoelastic plate equation (see \cite[Eq.~(1.1)]{MessaoudiMukiawa2016}), which describes flexural wave propagation and energy dissipation.
In a dispersive dielectric medium, the Cole--Cole constitutive relation describes the delayed polarization response to the electric field. Coupling this relation with Maxwell's equations gives the Cole--Cole Maxwell system (see \cite[Eqs.~(2.5a)--(2.5c)]{HuangWang2019}), which describes electromagnetic wave propagation in a Cole--Cole dispersive medium.

When the kernels are weakly singular at the origin, high-order time derivatives of the solution may be unbounded as $t\downarrow0$, even for initial data with high spatial regularity. Convergence analysis of numerical methods of arbitrarily high order therefore requires both the spatial regularity of each time derivative and its behavior near the initial time.
Brunner, Pedas, and Vainikko established high-order regularity estimates for Volterra integro-differential equations with weakly singular kernels and used them to obtain arbitrarily high-order convergence of collocation methods (see \cite[Theorems~2.5 and 4.1]{BrunnerPedasVainikko2001}).
For parabolic problems, \cite[Theorem~4.1]{MustaphaBrunner2011} gives estimates for high-order derivatives near the initial time and applies them to the convergence analysis of an $hp$-version discontinuous Galerkin method.
Estimates for space and time derivatives of solutions to a time-fractional diffusion equation are given in \cite[Theorems~4.1--4.2]{McLean2011}.
For hyperbolic problems, Saedpanah \cite{Saedpanah2014} used a Galerkin method to establish well-posedness and regularity estimates up to certain orders for a viscoelastic equation with two weakly singular kernels. However, the high-order regularity theorem~\cite[Theorem~5]{Saedpanah2014} requires sufficient smoothness of the kernels. Subsequently, Saedpanah \cite{Saedpanah2015} used a semigroup approach to study well-posedness for hyperbolic integro-differential equations allowing weakly singular kernels, while the regularity results of arbitrary order \cite[Theorem 2.7]{Saedpanah2015} remained restricted to sufficiently smooth kernels.

There are two main difficulties in establishing high-order regularity for \eqref{eq:abstract-pvide-operator}.
First, $\mathcal A_{\mathbb H}$ and $\mathcal A_{\nu,\mathbb H}$ generally do not commute. Simultaneous diagonalization therefore cannot be used to decouple \eqref{eq:abstract-pvide-operator} into independent scalar equations, and a uniform high-order spatial energy estimate is difficult to obtain directly from the spectral decomposition of a single spatial operator.
Second, repeated application of the Leibniz rule to the convolution terms produces endpoint values $g_\nu^{(j)}(0+)$. Since $g_\nu(0+)=+\infty$ is allowed here, the differentiation argument for smooth kernels cannot be applied directly.

We first construct a strongly continuous contraction semigroup on an extended history space to establish the well-posedness of weak and strong solutions and the dissipation law for the original energy functional.
To address the possible noncommutativity of the spatial operators, we assume the existence of a densely defined positive self-adjoint operator $\mathcal L_{\mathrm{sp}}\ge \mathcal I$ on $(\mathbb H,\mathfrak m)$, and consider the Hilbert scale $\{D(\mathcal L_{\mathrm{sp}}^{r/2})\}_{r\ge0}$ generated by its fractional powers (see~\cite[Sec.~8.4, pp.~210--214]{EnglHankeNeubauer1996} for the definition of a Hilbert scale). Moreover, we assume that $\mathcal L_{\mathrm{sp}}^{-1}$ is compact, so that $\mathbb H$ admits an orthogonal decomposition into the eigenspaces $\{E_j\}_{j\ge1}$ of $\mathcal L_{\mathrm{sp}}$.
The specific realization of $\mathcal L_{\mathrm{sp}}$ depends on the spatial operators and boundary conditions of the model under consideration, with concrete constructions provided in Section~\ref{wp:sec:applications}.

Building on this spectral decomposition, we impose a common eigenspace invariance condition: namely, that $D(\mathcal L_{\mathrm{sp}}^{1/2})=\mathbb V$ with equivalent norms, and that each spectral projection is symmetric with respect to $\mathfrak a_\nu$ ($\nu=0,\ldots,K$). This guarantees that each finite-dimensional eigenspace is a common invariant subspace for all spatial operators.

To establish high-order spatial regularity, we construct spectral Galerkin approximations based on the eigenspaces $\{E_j\}_{j=1}^{\infty}$. Exploiting the dissipativity of the energy functional, we derive high-order a priori estimates uniform with respect to the spectral truncation parameter, thereby proving that the weak solution preserves the spatial regularity of the initial data in the corresponding Hilbert scale.

To establish high-order temporal regularity, we extend the Vainikko spaces~\cite[(2.1)--(2.3)]{BrunnerPedasVainikko2001}, originally defined for scalar-valued functions, to Banach-space-valued function spaces in order to describe the singular behavior near $t=0$ of time derivatives of the spectral Galerkin approximations. Combining these bounds with high-order derivative estimates for weakly singular convolutions and the spatial a priori estimates derived above, we derive estimates for the high-order time derivatives of the strong solution in the norms of the Hilbert scale, thereby explicitly characterizing their singularities at the origin.

The rest of the paper is organized as follows.
Section~\ref{wp:sec:wellposed} gives the weak formulation of \eqref{eq:abstract-pvide-operator} and establishes the well-posedness of weak and strong solutions and the monotonicity of the energy.
Section~\ref{wp:sec:regularity} proves high-order spatial and temporal regularity.
Section~\ref{wp:sec:applications} applies the theory to three Timoshenko beam models, a viscoelastic plate equation, and a Cole--Cole Maxwell system.

\noindent\textbf{Notation.}
We write $\mathbb N_0:=\{0,1,2,\ldots\}$ and $\mathbb N:=\{1,2,\ldots\}$.
The continuous dual of $\mathbb V$ is denoted by $\mathbb V'$, and $\langle\cdot,\cdot\rangle$ denotes the duality pairing between $\mathbb V'$ and $\mathbb V$.
The symbol $\mathcal I$ denotes the identity operator on the space under consideration, and $\mathcal L(E)$ denotes the space of bounded linear operators on a Banach space $E$.
The notation $A\asymp B$ means $cB\le A\le CB$, where $c,C>0$ are independent of the quantities being estimated.
For a scalar function $g$ and a Banach space-valued function $f$, we write $(g*f)(t):=\int_0^t g(t-s)f(s)\,\dd s$ whenever the integral exists.

\section{Well-posedness of weak and strong solutions}\label{wp:sec:wellposed}
\subsection{Well-posedness of weak solutions}
The mappings corresponding to $\mathfrak m$, $\mathfrak a$, and $\mathfrak a_\nu$ are denoted by $\mathcal M:\mathbb H\to \mathbb V'$ and $\mathcal A,\mathcal A_\nu:\mathbb V\to \mathbb V'$, respectively.
For $w\in \mathbb V$, they are defined by $\langle\mathcal M f,w\rangle:=\mathfrak m(f,w)$ for $f\in \mathbb H$, and by $\langle\mathcal A z,w\rangle:=\mathfrak a(z,w)$ and $\langle\mathcal A_\nu z,w\rangle:=\mathfrak a_\nu(z,w)$ for $z\in \mathbb V$ and $\nu=0,\ldots,K$.

\begin{definition}[Weak solution]\label{wp:def:weak}
Let $(u_0,u_1)\in \mathbb V\times \mathbb H$ and $f\in L^1(0,T;\mathbb H)$, and replace the right-hand side of \eqref{eq:abstract-pvide-operator} by $f$.
A function $u\in C([0,T];\mathbb V)\cap C^1([0,T];\mathbb H)$ is called a weak solution if $u(0)=u_0$, $u'(0)=u_1$, and
\[
\frac{\dd^2}{\dd t^2}(\mathcal Mu)
+\mathcal Au-\sum_{\nu=1}^{K}g_\nu*\mathcal A_\nu u
=\mathcal Mf
\quad\text{in }\mathcal D'(0,T;\mathbb V').
\]
Equivalently, the distributional identity above means that, for every $w\in \mathbb V$ and $\varphi\in C_c^\infty(0,T)$,
\begin{equation}\label{wp:eq:weak-test}
\begin{aligned}
&\int_0^T\!\bigl[\mathfrak m(u(t),w)\varphi''(t)+\mathfrak a(u(t),w)\varphi(t)\bigr]\,\dd t\\
&\quad-\sum_{\nu=1}^{K}\int_0^T\!\int_0^t g_\nu(t-s)\mathfrak a_\nu(u(s),w)\,\dd s\,\varphi(t)\,\dd t
=\int_0^T\mathfrak m(f(t),w)\varphi(t)\,\dd t.
\end{aligned}
\end{equation}
Taking $f=0$ gives the weak formulation of \eqref{eq:abstract-pvide-operator}.
\end{definition}

We now rewrite \eqref{eq:abstract-pvide-operator} as a first-order evolution equation.
For each $\nu=1,\ldots,K$, set $N_\nu:=\{v\in \mathbb V:\mathfrak a_\nu(v,v)=0\}$ and equip the quotient space $\mathbb V/N_\nu$ with the norm $\|[v]\|_\nu:=\mathfrak a_\nu(v,v)^{1/2}$ and set $Y_\nu:=\overline{\mathbb V/N_\nu}^{\,\|\cdot\|_\nu}$.
The composition of the quotient map and the natural embedding, $\mathcal B_\nu v:=[v]\in Y_\nu$, is continuous. By the Cauchy--Schwarz inequality, the inner product on $Y_\nu$ is well defined by
\begin{equation}
(\mathcal B_\nu v,\mathcal B_\nu w)_{Y_\nu}
:=\mathfrak a_\nu(v,w),
\qquad v,w\in \mathbb V.
\label{wp:eq:channel-factor}
\end{equation}

Define the weighted history spaces and the extended phase space by
\[
 \Mcal_\nu:=L^2((0,\infty),g_\nu(s)\,\dd s;Y_\nu),\qquad
 \Xcal:=\mathbb V\times \mathbb H\times\prod_{\nu=1}^{K}\Mcal_\nu .
\]
Elements of $\Mcal_\nu$ are called history variables, where $s>0$ denotes the lag time. An element of $\Xcal$ contains the unknown $u$, its first time derivative, and the history variables associated with the kernels. Incorporating the history into an extended phase space is a classical semigroup approach to Volterra equations (see \cite[Ch.~6, p.~183; Ch.~13, pp.~340--341]{Pruss1993}).

For $\boldsymbol U_i:=(u_i,p_i,(\eta_{\nu,i})_{\nu=1}^K)\in\Xcal$, $i=1,2$, define the inner products on $\mathscr X$ and $\mathscr M_\nu$ by
\[
\begin{aligned}
 (\eta_{\nu,1},\eta_{\nu,2})_{\Mcal_\nu}
 &:=\int_0^\infty g_\nu(s)(\eta_{\nu,1}(s),\eta_{\nu,2}(s))_{Y_\nu}\,\dd s,\\
 (\boldsymbol U_1,\boldsymbol U_2)_{\Xcal}
 &:=\mathfrak a_\infty(u_1,u_2)+\mathfrak m(p_1,p_2)
    +\sum_{\nu=1}^{K}(\eta_{\nu,1},\eta_{\nu,2})_{\Mcal_\nu}.
\end{aligned}
\]
The corresponding norms are
\begin{equation}
\|\boldsymbol U_1\|_{\mathscr X}^2
:=\mathfrak a_\infty(u_1,u_1)
+\|p_1\|_{\mathfrak m}^2
+\sum_{\nu=1}^{K}\|\eta_{\nu,1}\|_{\mathscr M_{\nu}}^2,\quad
\|\eta_{\nu,1}\|_{\mathscr M_{\nu}}^2:=\int_0^\infty g_\nu(s)\|\eta_{\nu,1}(s)\|_{Y_\nu}^2\,\dd s.
\label{wp:eq:history-norm}
\end{equation}
Here, $\|\cdot\|_{Y_\nu}$ is the norm induced by $(\cdot,\cdot)_{Y_\nu}$.

To formulate the evolution of the history variables in a semigroup framework, for each $\nu=1,\ldots,K$ and $t\ge 0$, we define the right-shift operator $\mathcal T_\nu(t)$ on $\Mcal_\nu$ by
\[
(\mathcal T_\nu(t)\eta)(s):=
\begin{cases}
0, & 0<s\le t,\\
\eta(s-t), & s>t,
\end{cases}
\qquad \eta\in\Mcal_\nu.
\]
The basic semigroup and resolvent properties of $\{\mathcal T_\nu(t)\}_{t\ge 0}$ are collected in the following lemma.
\begin{lemma}\label{wp:lem:shift-domain}
For each $\nu=1,\ldots,K$, $\{\mathcal T_\nu(t)\}_{t\ge0}$ is a strongly continuous contraction semigroup with generator
\begin{equation}\label{wp:eq:transport}
 \mathcal D_\nu\eta=-\partial_s\eta,\qquad
 D(\mathcal D_\nu)=
 \{\eta\in\Mcal_\nu:\partial_s\eta\in\Mcal_\nu,\ \eta(0)=0\},
\end{equation}
where $\partial_s$ is understood in the distributional sense.
The operator $\mathcal D_\nu$ is dissipative, and, for $\lambda>0$ and $h\in\Mcal_\nu$, its resolvent satisfies
\begin{equation}\label{wp:eq:transport-resolvent}
\begin{aligned}
 [(\lambda\mathcal I-\mathcal D_\nu)^{-1}h](s)
   =\int_0^s \e^{-\lambda(s-r)}h(r)\,\dd r,\quad
 \|(\lambda\mathcal I-\mathcal D_\nu)^{-1}\|_{\mathcal L(\Mcal_\nu)}
   \le\lambda^{-1}.
\end{aligned}
\end{equation}
\end{lemma}
\begin{proof}
Since $g_\nu$ is nonincreasing, a change of variables gives
$\|\mathcal T_{\nu}(t)\eta\|_{\mathscr M_{\nu}}\le\|\eta\|_{\mathscr M_{\nu}}$.
The definition of $\mathcal T_\nu(t)$ then shows that $\{\mathcal T_\nu(t)\}_{t\ge0}$ is a semigroup of linear contractions on $\mathscr M_\nu$.
To prove strong continuity, fix $\eta\in\mathscr M_\nu$.
The space $C_c^1((0,\infty);Y_\nu)$ is dense in $\mathscr M_\nu$. Thus, for any $\varepsilon>0$, there exists $\phi\in C_c^1((0,\infty);Y_\nu)$ such that $\|\phi-\eta\|_{\mathscr M_\nu}<\varepsilon/3$.
By contractivity,
\[
\|\mathcal T_{\nu}(t)\eta-\eta\|_{\mathscr M_{\nu}}
\le
2\varepsilon/3
+\|\mathcal T_{\nu}(t)\phi-\phi\|_{\mathscr M_{\nu}}.
\]
Extend $\phi$ by zero to $(-\infty,0]$. Since $g_\nu\in L^1(0,\infty)$ and $\phi\in C_c^1(\R;Y_\nu)$, the dominated convergence theorem gives
$\lim_{t\downarrow0}\|\mathcal T_{\nu}(t)\phi-\phi\|_{\mathscr M_{\nu}}=0$.
It follows that $\lim_{t\downarrow0}\|\mathcal T_{\nu}(t)\eta-\eta\|_{\mathscr M_{\nu}}=0$.

We next determine the generator of $\{\mathcal T_\nu(t)\}_{t\ge0}$ and its domain.
For every $R>0$, $g_\nu(s)\ge g_\nu(R)>0$ for $0<s<R$, hence $\Mcal_\nu$ is continuously embedded in $L^2(0,R;Y_\nu)$.
If $\eta,\partial_s\eta\in\Mcal_\nu$, then $\eta\in H^1(0,R;Y_\nu)$ and has a trace at $s=0$.
If this trace is zero, extend both $\eta$ and $\partial_s\eta$ by zero to $(-\infty,0]$. Strong continuity of $\mathcal T_\nu(t)$ gives
\[
 \frac{\mathcal T_\nu(t)\eta-\eta}{t}
  =-\frac1t\int_0^t\mathcal T_\nu(r)\partial_s\eta\,\dd r
  \longrightarrow-\partial_s\eta\quad\text{in }\Mcal_\nu\quad(t\downarrow0).
\]
Conversely, suppose that $h\in\mathscr M_\nu$ satisfies
\[
\frac{\mathcal T_{\nu}(t)\eta-\eta}{t}
\longrightarrow h
\quad\text{in }\mathscr M_\nu\quad\text{as }t\downarrow0.
\]
We first show that $\eta'=-h$.
For any $\varphi\in C_c^\infty(0,\infty)$, since $g_\nu$ has a strictly positive lower bound on $\operatorname{supp}\varphi$, the following integrals are well defined, and a change of variables gives
\[
\begin{aligned}
\int_0^\infty
\frac{\mathcal T_{\nu}(t)\eta(s)-\eta(s)}{t}\varphi(s)\,\dd s
=
\int_0^\infty
\eta(r)
\frac{\varphi(r+t)-\varphi(r)}{t}\,\dd r.
\end{aligned}
\]
Passing to the limit as $t\to 0$, and applying the strong continuity of $\mathcal T_\nu$ on the left-hand side together with the dominated convergence theorem on the right-hand side, we obtain
\[
\int_0^\infty h\varphi(s)\,\dd s
=
\int_0^\infty\eta\varphi'(s)\,\dd s.
\]
Hence $\eta'=-h\in\mathscr M_\nu$, and thus $\eta\in H^1(0,T;Y_\nu)$.
It remains to prove that $\eta(0)=0$.
If $\eta(0)\ne0$, by the strong continuity of $\mathcal T_\nu(t)$, there exist constants $C>0$ and $t_0>0$ such that, for every $t\in(0,t_0)$,
\[
C\ge\frac1{t^2}
\int_0^t g_\nu(s)\|\eta(s)\|_{Y_\nu}^2\,\dd s,
\qquad 0<t<t_0.
\]
By the Sobolev embedding theorem, $\eta\in C([0,T];Y_\nu)$.
There is therefore $t_1>0$ such that $\|\eta(s)\|_{Y_\nu}^2\ge\tfrac12\|\eta(0)\|_{Y_\nu}^2$ for $0<s<t_1$.
Since $g_\nu(s)\ge g_\nu(t_1)>0$, we obtain, for $0<t<\min\{t_0,t_1\}$,
\[
C\ge\frac1{t^2}
\int_0^t g_\nu(s)\|\eta(s)\|_{Y_\nu}^2\,\dd s
\ge
\frac{g_\nu(t_1)\|\eta(0)\|_{Y_\nu}^2}{2t}.
\]
The right-hand side tends to infinity as $t\downarrow0$, a contradiction. Therefore $\eta(0)=0$.
Finally, the contractivity of $\mathcal T_\nu(t)$ and the Cauchy--Schwarz inequality imply that $\mathcal D_\nu$ is dissipative.
The resolvent formula for contraction semigroups (see \cite[Theorem~1.10, p.~55]{engelNagel2000}) gives \eqref{wp:eq:transport-resolvent}.
\end{proof}

We next define the generator of the first-order evolution equation.
For $\boldsymbol\eta:=(\eta_\nu)_{\nu=1}^K\in\prod_{\nu=1}^K\Mcal_\nu$ and $u\in \mathbb V$, define the linear functional $\mathcal F(u,\boldsymbol\eta)$ on $\mathbb V$ by
\begin{equation}\label{def:F}
 \langle\mathcal F(u,\boldsymbol\eta),w\rangle
 :=\mathfrak a_\infty(u,w)
 +\sum_{\nu=1}^{K}\left(\int_0^\infty g_\nu(s)\eta_\nu(s)\,\dd s,
                         \mathcal B_\nu w\right)_{Y_\nu},\qquad w\in \mathbb V.
\end{equation}
Each integral has $Y_\nu$-norm bounded by $\|g_\nu\|_{L^1(0,\infty)}^{1/2}\|\eta_\nu\|_{\Mcal_\nu}$, hence $\mathcal F(u,\boldsymbol\eta)\in \mathbb V'$.
Set $\mathcal M \mathbb H:=\{\mathcal Mz:z\in \mathbb H\}$ and define the operator $\mathbb A:D(\mathbb A)\subset\Xcal\to\Xcal$ by
\begin{equation}\label{wp:eq:generator-domain}
\begin{aligned}
 D(\mathbb A):=\{(u,p,\boldsymbol\eta)\in\Xcal:\;&p\in \mathbb V,\
   \eta_\nu\in D(\mathcal D_\nu)\ (\nu=1,\ldots,K),\
   \mathcal F(u,\boldsymbol\eta)\in\mathcal M \mathbb H\},\\
 \mathbb A(u,p,\boldsymbol\eta)
   &:=\bigl(p,-z,(\mathcal D_\nu\eta_\nu+\mathcal B_\nu p)_{\nu=1}^K\bigr),
   \qquad \mathcal Mz=\mathcal F(u,\boldsymbol\eta).
\end{aligned}
\end{equation}
Since $\mathbb V$ is dense in $\mathbb H$, the element $z\in \mathbb H$ satisfying $\mathcal Mz=\mathcal F(u,\boldsymbol\eta)$ is uniquely determined, ensuring that $\mathbb A$ is well defined. The next proposition shows that $\mathbb A$ generates a contraction semigroup on $\mathscr X$, which yields the well-posedness of the corresponding abstract Cauchy problem.

\begin{proposition}\label{wp:prop:history-generator}
The operator $\mathbb A$ is maximally dissipative and generates a strongly continuous contraction semigroup $\{\mathbb S(t)\}_{t\ge0}$ on $\Xcal$.
Moreover, for any $\boldsymbol U_0\in D(\mathbb A)$, there exists a unique $\boldsymbol U\in C([0,\infty);D(\mathbb A))\cap C^1([0,\infty);\mathscr X)$ such that $\boldsymbol U(t)=\mathbb S(t)\boldsymbol U_0$ and
\begin{equation}\label{eq:A_equ}
    \begin{cases}
    \boldsymbol U'(t)=\mathbb A\boldsymbol U(t),&t\ge0,\\
    \boldsymbol U(0)=\boldsymbol U_0.
    \end{cases}
\end{equation}
\end{proposition}
\begin{proof}
Let $\boldsymbol U:=(u,p,\boldsymbol\eta)\in D(\mathbb A)$.
By~\eqref{def:F}
and $\mathcal Mz=\mathcal F(u,\boldsymbol\eta)$, a direct calculation of
$(\mathbb A\boldsymbol U,\boldsymbol U)_{\mathscr X}$, together with the dissipativity of $\mathcal D_\nu$, gives
\[
 (\mathbb A\boldsymbol U,\boldsymbol U)_{\Xcal}
   =\sum_{\nu=1}^{K}(\mathcal D_\nu\eta_\nu,\eta_\nu)_{\Mcal_\nu}\le0.
\]
To verify the maximality of $\mathbb A$, let $\lambda>0$ and $\boldsymbol F:=(f_0,f_1,(h_\nu)_{\nu=1}^{K})\in\Xcal$ be given, and consider the resolvent equation $(\lambda\mathcal I-\mathbb A)\boldsymbol U=\boldsymbol F$ for $\boldsymbol U\in D(\mathbb A)$. Its first and history components give
\begin{equation}\label{eq:first_history}
p=\lambda u-f_0,\qquad
\eta_\nu(s)=\frac{1-\e^{-\lambda s}}{\lambda}\mathcal B_\nu p
+[(\lambda\mathcal I-\mathcal D_\nu)^{-1}h_\nu](s).
\end{equation}
Set $\widehat g_\nu(\lambda):=\int_0^\infty\e^{-\lambda s}g_\nu(s)\,\dd s$,
$b_\nu(\lambda):=(\|g_\nu\|_{L^1(0,\infty)}-\widehat g_\nu(\lambda))/\lambda$, and
$\zeta_\nu:=\int_0^\infty g_\nu(s)[(\lambda\mathcal I-\mathcal D_\nu)^{-1}h_\nu](s)\,\dd s$.
Substituting \eqref{eq:first_history} into the second component of the equation and using the notations introduced above, we obtain the following variational problem for $u\in \mathbb V$:
\begin{equation}\label{wp:eq:elliptic-resolvent}
\begin{aligned}
&\lambda^2\mathfrak m(u,w)+\mathfrak a(u,w)
-\sum_{\nu=1}^{K}\widehat g_\nu(\lambda)\mathfrak a_\nu(u,w)\\
&\quad=\mathfrak m(f_1+\lambda f_0,w)
+\sum_{\nu=1}^{K}b_\nu(\lambda)\mathfrak a_\nu(f_0,w)
-\sum_{\nu=1}^{K}(\zeta_\nu,\mathcal B_\nu w)_{Y_\nu},
\qquad w\in \mathbb V.
\end{aligned}
\end{equation}
Since $0\le\widehat g_\nu(\lambda)\le\|g_\nu\|_{L^1(0,\infty)}$, the left-hand side of~\eqref{wp:eq:elliptic-resolvent} with $w=u$ satisfies
\[
\lambda^2\|u\|_{\mathfrak m}^2
+\mathfrak a(u,u)
-\sum_{\nu=1}^{K}\widehat g_\nu(\lambda)\mathfrak a_\nu(u,u)
\ge
\lambda^2\|u\|_{\mathfrak m}^2+c_\infty\|u\|_{\mathbb V}^2.
\]
Since the left-hand side of~\eqref{wp:eq:elliptic-resolvent} defines a continuous coercive bilinear form on $\mathbb V$ and the right-hand side belongs to $\mathbb V'$, the Lax--Milgram theorem~\cite[Corollary~5.8, p.~140]{Brezis2011} yields a unique solution $u\in \mathbb V$. Substituting $u$ back into~\eqref{eq:first_history} and the second component of the resolvent equation gives $p\in \mathbb V$, $\eta_\nu\in D(\mathcal D_\nu)$, and $\mathcal F(u,(\eta_\nu)_{\nu=1}^K)=\mathcal M(f_1-\lambda p)$, which shows that $\boldsymbol U\in D(\mathbb A)$. Consequently, $-\mathbb A$ is maximally monotone, and its domain $D(\mathbb A)$ is dense in $\Xcal$ by~\cite[Proposition~7.1(a)]{Brezis2011}. Applying the Hille--Yosida theorem to $-\mathbb A$ (see~\cite[Theorem~7.4 and Remark~5 in Section~7.2]{Brezis2011}) then generates the strongly continuous contraction semigroup $\{\mathbb S(t)\}_{t\ge0}$ and yields~\eqref{eq:A_equ}.
\end{proof}

To recover the original equation~\eqref{eq:abstract-pvide-operator} from the first-order system~\eqref{eq:A_equ} on the extended phase space $\Xcal$, we next characterize the explicit form of the semigroup evolution $\mathbb S(t)\boldsymbol U_0$.
\begin{lemma}\label{wp:lem:history-identification}
Given $(u_0,u_1)\in \mathbb V\times \mathbb H$, let
\begin{equation}\label{eq:U0}
     \boldsymbol U_0:=(u_0,u_1,(\mathcal B_\nu u_0)_{\nu=1}^K),\qquad
 \boldsymbol U(t):=\mathbb S(t)\boldsymbol U_0
             =(u(t),p(t),(\eta_\nu^{\,t})_{\nu=1}^K),\quad t\in[0,T].
\end{equation}
Then $u\in C([0,T];\mathbb V)\cap C^1([0,T];\mathbb H)$, $p=u'$, and
\begin{equation}\label{wp:eq:physical-history}
 \eta_\nu^{\,t}(s)=
 \begin{cases}
 \mathcal B_\nu[u(t)-u(t-s)],&0<s\le t,\\
 \mathcal B_\nu u(t),&s>t,
 \end{cases}
 \quad t\in[0,T],\quad\nu=1,\ldots,K.
\end{equation}
\end{lemma}
\begin{proof}
Choose $\boldsymbol U_0^{(n)}\in D(\mathbb A)$ converging to $\boldsymbol U_0$ in $\Xcal$, and set
$\boldsymbol U_n(t):=\mathbb S(t)\boldsymbol U_0^{(n)}=(u_n(t),p_n(t),(\eta_{\nu,n}^{\,t})_{\nu=1}^K)$.
By \eqref{eq:A_equ}, $\boldsymbol U_n(t)$ satisfies
\begin{equation}\label{eq:Un}
 \boldsymbol U_n'=\mathbb A\boldsymbol U_n,\quad
 \boldsymbol U_n(0)=\boldsymbol U_0^{(n)},\quad
 \boldsymbol U_n\in C([0,T];D(\mathbb A))\cap C^1([0,T];\Xcal).
\end{equation}
In particular, $u_n'=p_n$ in $\mathbb V$.
The variation-of-constants formula for the history components (see \cite[Definition~7.2, p.~437, and Corollary~7.6, p.~440]{engelNagel2000}) gives
\begin{equation}
\eta_{\nu,n}^t
=\mathcal T_\nu(t)\eta_{\nu,n}^0
+\int_0^t\mathcal T_\nu(t-r)\mathcal B_\nu p_n(r)\,\dd r.
\label{wp:eq:history-variation}
\end{equation}
Combining the first component $u_n'=p_n$ of~\eqref{eq:Un} with the definition of the right-shift semigroup $\{\mathcal T_\nu(t)\}_{t\ge0}$, a direct calculation of~\eqref{wp:eq:history-variation} gives
\begin{equation}\label{wp:eq:approximating-history}
 \eta_{\nu,n}^{\,t}(s)=
 \begin{cases}
 \mathcal B_\nu[u_n(t)-u_n(t-s)],&0<s\le t,\\
 \eta_{\nu,n}^{\,0}(s-t)+\mathcal B_\nu[u_n(t)-u_n(0)],&s>t.
 \end{cases}
\end{equation}
Contractivity of $\mathbb S(t)$ implies $\boldsymbol U_n\to\boldsymbol U$ in $C([0,T];\Xcal)$.
In particular,
\[
u_n\to u\quad\text{in }C([0,T];\mathbb V),\qquad
p_n\to p\quad\text{in }C([0,T];\mathbb H),\qquad
\eta_{\nu,n}^t\to\eta_\nu^t\quad\text{in }C([0,T];\Mcal_\nu).
\]
Passing to the limit in $u_n(t)-u_n(0)=\int_0^tp_n(r)\,\dd r$ gives $u\in C^1([0,T];\mathbb H)$ and $u'=p$.
It remains to prove~\eqref{wp:eq:physical-history}. Since $\mathcal B_\nu:\mathbb V\to Y_\nu$ is bounded, the term involving $u_n$ in~\eqref{wp:eq:approximating-history} converges in $\mathscr M_\nu$. Moreover, the convergence $\boldsymbol U_0^{(n)}\to\boldsymbol U_0$ in $\Xcal$ directly implies that $\eta_{\nu,n}^{\,0}\to\mathcal B_\nu u_0$ in $\Mcal_\nu$, which, by the contractivity of $\mathcal T_\nu(t)$, yields $\mathcal T_\nu(t)\eta_{\nu,n}^{\,0}\to\mathcal T_\nu(t)(\mathcal B_\nu u_0)$ in $C([0,T];\Mcal_\nu)$. Passing to the limit as $n\to\infty$ in~\eqref{wp:eq:approximating-history} thus gives~\eqref{wp:eq:physical-history}.
\end{proof}

\begin{theorem}\label{wp:thm:weak}
For every $(u_0,u_1)\in \mathbb V\times \mathbb H$, equation~\eqref{eq:abstract-pvide-operator} has a unique weak solution $u\in C([0,T];\mathbb V)\cap C^1([0,T];\mathbb H)$.
The original energy \eqref{wp:eq:original-energy} and $u$ satisfy
\begin{align}
\mathcal H(u)(t_2)&\le\mathcal H(u)(t_1),\qquad0\le t_1\le t_2\le T,\label{wp:eq:weak-energy}\\
\sup_{0\le t\le T}\bigl(\|u(t)\|_{\mathbb V}+\|u'(t)\|_{\mathbb H}\bigr)
&\le C\bigl(\|u_0\|_{\mathbb V}+\|u_1\|_{\mathbb H}\bigr).\label{wp:eq:weak-stability}
\end{align}
Moreover, for any $f\in L^1(0,T;\mathbb H)$, the inhomogeneous equation~\eqref{eq:abstract-pvide-operator} (in the weak sense~\eqref{wp:eq:weak-test}) admits a unique weak solution satisfying
\begin{equation}\label{wp:eq:forced-stability}
 \sup_{0\le t\le T}\bigl(\|u(t)\|_{\mathbb V}+\|u'(t)\|_{\mathbb H}\bigr)
 \le C\bigl(\|u_0\|_{\mathbb V}+\|u_1\|_{\mathbb H}+\|f\|_{L^1(0,T;\mathbb H)}\bigr).
\end{equation}
\end{theorem}
\begin{proof}
Returning to the first-order evolution equation~\eqref{eq:Un}, we observe that its first two components satisfy $u_n'(t)=p_n(t)$ and $p_n'(t)=-z_n(t)$, where $\mathcal Mz_n(t)=\mathcal F(u_n(t),\boldsymbol\eta_n^t)$ with $\boldsymbol\eta_n^t:=(\eta_{\nu,n}^t)_{\nu=1}^K$. Eliminating $p_n$ and $z_n$, we obtain, for every $\varphi\in C_c^\infty(0,T)$,
\[
 \int_0^T\mathcal Mu_n''(t)\varphi(t)\,\dd t
 +\int_0^T\mathcal F(u_n,\boldsymbol\eta_n^t)\varphi(t)\,\dd t=0.
\]
Pairing the above identity with an arbitrary $w\in \mathbb V$ and using the definition of $\mathcal M$ together with the commutativity of bounded linear functionals with Bochner integration, we integrate the first term by parts twice in $t$ to deduce
\begin{equation}\label{eq:mF}
 \int_0^T\mathfrak m(u_n(t),w)\varphi''(t)\,\dd t
 +\int_0^T\langle\mathcal F(u_n,\boldsymbol\eta_n^t),w\rangle\varphi(t)\,\dd t=0.
\end{equation}
Passing to the limit as $n\to\infty$ in~\eqref{eq:mF} using the continuity of $\mathcal F$ and the convergence $\boldsymbol U_n\to\boldsymbol U$ in $C([0,T];\Xcal)$, we see that~\eqref{eq:mF} remains valid with $(u_n,\boldsymbol\eta_n^t)$ replaced by $(u,\boldsymbol\eta^t)$, where $u\in C([0,T];\mathbb V)\cap C^1([0,T];\mathbb H)$ by Lemma~\ref{wp:lem:history-identification}. Moreover, substituting the explicit representation~\eqref{wp:eq:physical-history} into the definition~\eqref{def:F} of $\mathcal F$ yields
\begin{equation}\label{wp:eq:history-weak-form}
 \langle\mathcal F(u(t),(\eta_\nu^{\,t})_{\nu=1}^K),w\rangle
 =\mathfrak a(u(t),w)
   -\sum_{\nu=1}^K\int_0^t g_\nu(t-s)\mathfrak a_\nu(u(s),w)\,\dd s.
\end{equation}
Consequently, $u$ satisfies~\eqref{wp:eq:weak-test} with $f=0$. Moreover, since $\boldsymbol U(0)=\boldsymbol U_0$ by~\eqref{eq:U0}, we have $u(0)=u_0$ and $u'(0)=u_1$, which shows that $u$ is a weak solution of~\eqref{eq:abstract-pvide-operator}.

Using \eqref{wp:eq:physical-history}, a direct calculation gives
\[
 \|\eta_\nu^{\,t}\|_{\Mcal_\nu}^2
 =\int_0^t g_\nu(t-s)\mathfrak a_\nu(u(t)-u(s),u(t)-u(s))\,\dd s
 +(\|g_\nu\|_{L^1(0,\infty)}-G_\nu(t))\mathfrak a_\nu(u(t),u(t)).
\]
Summing the above identity over $\nu=1,\ldots,K$ and adding $\mathfrak a_\infty(u(t),u(t))+\|p(t)\|_{\mathfrak m}^2$ to both sides, we deduce from~\eqref{wp:eq:residual-coercivity}, \eqref{wp:eq:original-energy}, and~\eqref{wp:eq:history-norm} that
\begin{equation}\label{wp:eq:energy-history-identity}
 \|\boldsymbol U(t)\|_{\Xcal}^2=2\mathcal H(u)(t).
\end{equation}
Since $\boldsymbol U(t_2)=\mathbb S(t_2-t_1)\boldsymbol U(t_1)$ for all $0\le t_1\le t_2\le T$, the contractivity of $\{\mathbb S(t)\}_{t\ge0}$ and identity~\eqref{wp:eq:energy-history-identity} immediately imply~\eqref{wp:eq:weak-energy}. In particular, setting $t_1=0$ in~\eqref{wp:eq:weak-energy} and invoking~\eqref{wp:eq:coercivity} along with $2\mathcal H(u)(0)=\|u_1\|_{\mathfrak m}^2+\mathfrak a(u_0,u_0)$ yields the stability estimate~\eqref{wp:eq:weak-stability}.

We next prove uniqueness. Let $u$ be a weak solution corresponding to zero initial data, and define $\eta_\nu^{\,t}$ via~\eqref{wp:eq:physical-history} so that $\boldsymbol U(t):=(u(t),u'(t),(\eta_\nu^{\,t})_{\nu=1}^K)\in C([0,T];\Xcal)$. Integrating in time, set
\[
\boldsymbol W(t):=\int_0^t\boldsymbol U(r)\,\dd r=\bigl(W_u(t),W_p(t),(W_{\eta,\nu}(t))_{\nu=1}^K\bigr), \qquad t\in[0,T].
\]
Since $u(0)=0$, we immediately have $W_p(t)=\int_0^t u'(r)\,\dd r=u(t)\in \mathbb V$. A direct calculation using~\eqref{wp:eq:physical-history} yields $W_{\eta,\nu}(t,s)=\int_{(t-s)_+}^t\mathcal B_\nu u(r)\,\dd r$, from which it follows that $W_{\eta,\nu}(t,0)=0$ and
\[
\partial_sW_{\eta,\nu}(t,s)
=\begin{cases}
\mathcal B_\nu u(t-s),&0<s<t,\\
0,&s>t.
\end{cases}
\]
It follows that $W_{\eta,\nu}(t)\in D(\mathcal D_\nu)$ and
\begin{equation}
\mathcal D_\nu W_{\eta,\nu}(t)
+\mathcal B_\nu W_p(t)=\eta_\nu^t.
\label{wp:eq:integrated-history-generator}
\end{equation}
Since \(\mathcal F\) is a bounded linear operator, it commutes with Bochner integration:
$\int_0^t\mathcal F(u(r),\boldsymbol\eta^r)\,\dd r=\mathcal F(W_u(t),W_\eta(t))$.
Integrating the weak equation \eqref{wp:eq:weak-test} once in time and using the zero initial data yields
\begin{equation}
\mathcal Mu'(t)+\mathcal F(W_u(t),W_\eta(t))=0.
\label{wp:eq:integrated-weak-equation}
\end{equation}
Hence $\boldsymbol W(t)\in D(\mathbb A)$.
Together with $W_u'=u$, $W_p'=u'$, \eqref{wp:eq:integrated-history-generator}, and \eqref{wp:eq:integrated-weak-equation}, this gives
\begin{equation}\label{wp:eq:W-classical}
 \boldsymbol W(t)\in D(\mathbb A),\qquad
 \boldsymbol W'(t)=\mathbb A\boldsymbol W(t),\qquad
 \boldsymbol W(0)=0.
\end{equation}
The dissipativity of $\mathbb A$ implies $\tfrac12\frac{\dd}{\dd t}\|\boldsymbol W(t)\|_{\Xcal}^2\le0$.
Thus $\boldsymbol W=0$, and consequently $u=W_u'\equiv0$.

We finally consider the inhomogeneous case. Let $\boldsymbol F(t):=(0,f(t),0,\ldots,0)$, which belongs to $L^1(0,T;\Xcal)$ since $\|\boldsymbol F(t)\|_{\Xcal}=\|f(t)\|_{\mathfrak m}$. Choose approximating sequences $f_n\in C_c^\infty(0,T;\mathbb H)$ with $f_n\to f$ in $L^1(0,T;\mathbb H)$ and $\boldsymbol U_0^{(n)}\in D(\mathbb A)$ with $\boldsymbol U_0^{(n)}\to\boldsymbol U_0$ in $\Xcal$, and set $\boldsymbol F_n(t):=(0,f_n(t),0,\ldots,0)$ so that $\boldsymbol F_n\to\boldsymbol F$ in $L^1(0,T;\Xcal)$. Then, by~\cite[Corollary~7.6, p.~440]{engelNagel2000}, $\boldsymbol U_n(t):=\mathbb S(t)\boldsymbol U_0^{(n)}+\int_0^t\mathbb S(t-r)\boldsymbol F_n(r)\,\dd r$ lies in $C([0,\infty);D(\mathbb A))\cap C^1([0,\infty);\Xcal)$ and uniquely solves
\begin{equation}\label{eq:Un_force}
 \begin{cases}
 \boldsymbol U_n'(t)=\mathbb A\boldsymbol U_n(t)+\boldsymbol F_n(t),&t\ge0,\\
 \boldsymbol U_n(0)=\boldsymbol U_0^{(n)}.
 \end{cases}
\end{equation}
Define
\begin{equation}
\boldsymbol U(t):=\mathbb S(t)\boldsymbol U_0
+\int_0^t\mathbb S(t-r)\boldsymbol F(r)\,\dd r.
\label{wp:eq:duhamel}
\end{equation}
By the contractivity of $\mathbb S(t)$ and the convergence of $\boldsymbol F_n$, we have $\boldsymbol U_n\to\boldsymbol U$ in $C([0,T];\Xcal)$; consequently, the relations $p=u'$ and~\eqref{wp:eq:physical-history} from Lemma~\ref{wp:lem:history-identification} continue to hold. Moreover, since the second component of~\eqref{eq:Un_force} is $p_n'=-z_n+f_n$, testing~\eqref{eq:Un_force} and integrating by parts as in the homogeneous case yields, for every $w\in \mathbb V$ and $\varphi\in C_c^\infty(0,T)$,
\[
 \int_0^T\mathfrak m(u_n(t),w)\varphi''(t)\,\dd t
 +\int_0^T\langle\mathcal F(u_n,\boldsymbol\eta_n^t),w\rangle\varphi(t)\,\dd t
 =\int_0^T\mathfrak m(f_n(t),w)\varphi(t)\,\dd t.
\]
Passing to the limit as $n\to\infty$ by the convergence of $f_n$ and $\boldsymbol U_n$ shows that $u$ satisfies~\eqref{wp:eq:weak-test}, and uniqueness follows identically to the homogeneous case. Finally, applying the contractivity of $\{\mathbb S(t)\}_{t\ge0}$ to~\eqref{wp:eq:duhamel} yields $\|\boldsymbol U(t)\|_{\Xcal}\le\|\boldsymbol U_0\|_{\Xcal}+\int_0^t\|f(r)\|_{\mathfrak m}\,\dd r$; combining this bound with~\eqref{wp:eq:energy-history-identity} gives $\sqrt{2\mathcal H(u)(t)}\le\sqrt{\mathfrak a(u_0,u_0)+\|u_1\|_{\mathfrak m}^2}+\int_0^t\|f(r)\|_{\mathfrak m}\,\dd r$, which establishes~\eqref{wp:eq:forced-stability}.
\end{proof}

\subsection{Well-posedness of strong solutions}
\begin{definition}[Strong solution]\label{wp:def:strong}
For $(u_0,u_1)\in D(\mathcal A_{\mathbb H})\times \mathbb V$, a function $u$ is called a strong solution of \eqref{eq:abstract-pvide-operator} if
$u\in C([0,T];D(\mathcal A_{\mathbb H}))\cap C^1([0,T];\mathbb V)\cap C^2([0,T];\mathbb H)$
and \eqref{wp:eq:strong-equation} holds in $\mathbb H$.
\end{definition}
Since a strong solution is required to satisfy~\eqref{wp:eq:strong-equation} in $\mathbb H$, a closer examination of the domains of the spatial operators is needed. Our strategy is to first solve the inhomogeneous weak problem satisfied by $p=u'$ and then recover a strong solution to the original equation. Differentiating~\eqref{wp:eq:strong-equation} formally with respect to time shows that the equation for $p$ involves the inhomogeneous term $f(t)=\sum_{\nu=1}^{K}g_\nu(t)\mathcal A_{\nu,\mathbb H}u_0$; applying Theorem~\ref{wp:thm:weak} to this problem requires $\mathcal A_{\nu,\mathbb H}u_0\in \mathbb H$ for all $\nu=1,\ldots,K$. Given that the natural space of initial data for strong solutions is $D(\mathcal A_{\mathbb H})\times \mathbb V$, we introduce the following domain compatibility condition on the spatial operators
\begin{equation}\label{wp:eq:domain-inclusion}\equationlabelalias{wp:ass:domain}
 D(\mathcal A_{\mathbb H})\subseteq\bigcap_{\nu=1}^{K}D(\mathcal A_{\nu,\mathbb H}).
\end{equation}
The following proposition gives the basic properties of $\mathcal A_{\mathbb H}$ and $\mathcal A_{\nu,\mathbb H}$.

\begin{proposition}\label{prop:Ah_Auh}
The operator $\mathcal A_{\mathbb H}$ is densely defined, positive, self-adjoint, and closed in $(\mathbb H,\mathfrak m)$.
Its inverse $\mathcal A_{\mathbb H}^{-1}:\mathbb H\to \mathbb V$ is bounded, and $\|z\|_{D(\mathcal A_{\mathbb H})}:=\|\mathcal A_{\mathbb H}z\|_{\mathfrak m}$ is equivalent to the graph norm.
Each $\mathcal A_{\nu,\mathbb H}$ is symmetric and monotone on its domain.
If \eqref{wp:eq:domain-inclusion} holds, then
\begin{equation}\label{wp:eq:common-domain}
 \sum_{\nu=1}^{K}\|\mathcal A_{\nu,\mathbb H}z\|_{\mathfrak m}
 \le C\|z\|_{D(\mathcal A_{\mathbb H})},\qquad z\in D(\mathcal A_{\mathbb H}).
\end{equation}
\end{proposition}
\begin{proof}
Symmetry and nonnegativity of $\mathfrak m$, $\mathfrak a$, and $\mathfrak a_\nu$ show that $\mathcal A_{\mathbb H}$ and $\mathcal A_{\nu,\mathbb H}$ are symmetric and monotone.
For every $f\in \mathbb H$, the Lax--Milgram theorem gives a unique $z\in \mathbb V$ such that
\[
\mathfrak m(z,w)+\mathfrak a(z,w)=\mathfrak m(f,w),\qquad w\in \mathbb V.
\]
This is equivalent to $(\mathcal I+\mathcal A_{\mathbb H})z=f$, showing that $\mathcal A_{\mathbb H}$ is maximally monotone. Together with symmetry, \cite[Propositions~7.1 and~7.6, pp.~181 and~193]{Brezis2011} then implies that $\mathcal A_{\mathbb H}$ is self-adjoint and closed, with $D(\mathcal A_{\mathbb H})$ dense in $\mathbb H$.
The Lax--Milgram theorem also gives $\mathcal A_{\mathbb H}^{-1}:\mathbb H\to \mathbb V$.
Coercivity of $\mathfrak a$ implies boundedness of this inverse and equivalence of $\|z\|_{D(\mathcal A_{\mathbb H})}=\|\mathcal A_{\mathbb H}z\|_{\mathfrak m}$ with the graph norm.

To prove~\eqref{wp:eq:common-domain}, observe from~\eqref{wp:eq:domain-inclusion} that the restriction $T_\nu:=\mathcal A_{\nu,\mathbb H}|_{D(\mathcal A_{\mathbb H})}$ is a well-defined linear operator from $D(\mathcal A_{\mathbb H})$ into $\mathbb H$. We verify that $T_\nu$ is closed. Suppose that $z_n\to z$ in $D(\mathcal A_{\mathbb H})$ and $T_\nu z_n\to y$ in $\mathbb H$. Since $D(\mathcal A_{\mathbb H})\hookrightarrow \mathbb V$, one also has $z_n\to z$ in $\mathbb V$. Passing to the limit as $n\to\infty$ in $\mathfrak m(T_\nu z_n,w)=\mathfrak a_\nu(z_n,w)$ and using the continuity of $\mathfrak m$ and $\mathfrak a_\nu$, we obtain $\mathfrak m(y,w)=\mathfrak a_\nu(z,w)$ for all $w\in \mathbb V$. Consequently, $z\in D(\mathcal A_{\nu,\mathbb H})$ and $T_\nu z=\mathcal A_{\nu,\mathbb H}z=y$, which shows that $T_\nu$ is closed. By the closed graph theorem~\cite[Theorem~2.9]{Brezis2011}, there exists a constant $C_\nu>0$ such that $\|\mathcal A_{\nu,\mathbb H}z\|_{\mathfrak m}\le C_\nu\|z\|_{D(\mathcal A_{\mathbb H})}$ for all $z\in D(\mathcal A_{\mathbb H})$. Summing over $\nu=1,\ldots,K$ yields~\eqref{wp:eq:common-domain} with $C:=\sum_{\nu=1}^K C_\nu$.
\end{proof}

The following lemma establishes the unique solvability and an a priori estimate for a linear Volterra integral equation of the second kind in a Banach space.
\begin{lemma}\label{wp:lem:volterra}
Let $E$ be a Banach space, $\mathcal K_\nu\in\mathcal L(E)$, and $k_\nu\in L^1(0,T)$ for $\nu=1,\ldots,K$.
For every $r\in C([0,T];E)$, the equation
\begin{equation}
 y(t)=r(t)+\sum_{\nu=1}^{K}\int_0^t k_\nu(t-\tau)\mathcal K_\nu y(\tau)\,\dd\tau
\label{wp:eq:banach-volterra}
\end{equation}
has a unique solution in $C([0,T];E)$ satisfying
\begin{equation}
\|y\|_{C([0,T];E)}\le C_T\|r\|_{C([0,T];E)}.
\label{wp:eq:banach-volterra-bound}
\end{equation}
The constant $C_T$ may depend on $T$, $\|\mathcal K_\nu\|_{\mathcal L(E)}$, and $\|k_\nu\|_{L^1(0,T)}$.
\end{lemma}
\begin{proof}
For ${\zeta}>0$, introduce the equivalent norm
$\|y\|_{\zeta}:=\sup_{0\le t\le T}\e^{-{\zeta} t}\|y(t)\|_E$ on $C([0,T];E)$.
Define the Volterra integral operator
$ (\mathscr Vy)(t):=\sum_{\nu=1}^K\int_0^t k_\nu(t-s)\mathcal K_\nu y(s)\,\dd s$
and its induced norm
$\|\mathscr V\|_{\zeta}:=\sup_{y\ne0}\|\mathscr Vy\|_{\zeta}/\|y\|_{\zeta}$.
For $0\le t\le T$,
\begin{align*}
\e^{-{\zeta} t}\|(\mathscr V y)(t)\|_E
&\le
\sum_{\nu=1}^{K}\|\mathcal K_\nu\|_{\mathcal L(E)}
\int_0^t\e^{-{\zeta}(t-s)}|k_\nu(t-s)|
\e^{-{\zeta} s}\|y(s)\|_E\,\dd s\\
&\le
\left(\sum_{\nu=1}^{K}\|\mathcal K_\nu\|_{\mathcal L(E)}
\int_0^T\e^{-{\zeta} r}|k_\nu(r)|\,\dd r\right)\|y\|_{\zeta}.
\end{align*}
Consequently,
\begin{equation}
\|\mathscr V\|_{\zeta}
\le\sum_{\nu=1}^{K}\|\mathcal K_\nu\|_{\mathcal L(E)}
\int_0^T\e^{-{\zeta} s}|k_\nu(s)|\,\dd s.
\label{wp:eq:volterra-operator-bound}
\end{equation}
Since $k_\nu\in L^1(0,T)$, dominated convergence shows that the right-hand side tends to zero as ${\zeta}\to\infty$.
Choose ${\zeta}$ large enough that $\|\mathscr V\|_{\zeta}<1$.
Then $\mathcal I-\mathscr V$ is invertible, giving a unique solution of \eqref{wp:eq:banach-volterra} in $C([0,T];E)$.
Finally, $\|y\|_{C([0,T];E)}\le\e^{{\zeta} T}\|y\|_{\zeta}$ and $\|r\|_{\zeta}\le\|r\|_{C([0,T];E)}$ give \eqref{wp:eq:banach-volterra-bound}.
\end{proof}

Combining Proposition~\ref{prop:Ah_Auh} with this lemma yields the well-posedness of strong solutions to~\eqref{eq:abstract-pvide-operator}, as stated in the next theorem.
\begin{theorem}\label{wp:thm:strong}
Suppose that \eqref{wp:eq:domain-inclusion} holds.
For every $(u_0,u_1)\in D(\mathcal A_{\mathbb H})\times \mathbb V$, equation~\eqref{eq:abstract-pvide-operator} has a unique strong solution satisfying the energy dissipation inequality \eqref{wp:eq:weak-energy} and
\begin{equation}\label{wp:eq:strong-estimate}
\|u\|_{C([0,T];D(\mathcal A_{\mathbb H}))}+\|u'\|_{C([0,T];\mathbb V)}+\|u''\|_{C([0,T];\mathbb H)}
\le C_T\bigl(\|u_0\|_{D(\mathcal A_{\mathbb H})}+\|u_1\|_{\mathbb V}\bigr).
\end{equation}
\end{theorem}
\begin{proof}
Set $f(t):=\sum_{\nu=1}^Kg_\nu(t)\mathcal A_{\nu,\mathbb H}u_0$.
By \eqref{wp:eq:domain-inclusion}, $f\in L^1(0,T;\mathbb H)$ and $\|f\|_{L^1(0,T;\mathbb H)}\le C\|\mathcal A_{\mathbb H}u_0\|_{\mathfrak m}$.
Applying the inhomogeneous result in Theorem~\ref{wp:thm:weak}, we obtain a unique weak solution
$p\in C([0,T];\mathbb V)\cap C^1([0,T];\mathbb H)$ satisfying the weak equation
\begin{equation}
\frac{\dd^2}{\dd t^2}(\mathcal Mp)
+\mathcal Ap-\sum_{\nu=1}^{K}g_\nu*\mathcal A_\nu p
=\mathcal Mf
\quad\text{in }\mathcal D'(0,T;\mathbb V'),
\label{wp:eq:velocity-problem}
\end{equation}
with $p(0)=u_1$ and $p'(0)=-\mathcal A_{\mathbb H}u_0$.
Equations~\eqref{wp:eq:forced-stability} and \eqref{wp:eq:common-domain} imply
\begin{equation}
\|p\|_{C([0,T];\mathbb V)}+\|p'\|_{C([0,T];\mathbb H)}
\le C_T\bigl(\|u_0\|_{D(\mathcal A_{\mathbb H})}+\|u_1\|_{\mathbb V}\bigr).
\label{wp:eq:velocity-bound}
\end{equation}
Define $u(t):=u_0+\int_0^tp(r)\,\dd r$.
Then $u\in C^1([0,T];\mathbb V)\cap C^2([0,T];\mathbb H)$ and $u'=p$.
Integrating by parts once in the first term on the left-hand side of~\eqref{wp:eq:velocity-problem} gives
\[
 \frac{\dd}{\dd t}(\mathcal Mp')
 =\mathcal Mf-\mathcal Ap+\sum_{\nu=1}^{K}g_\nu*\mathcal A_\nu p
 \quad\text{in }\mathcal D'(0,T;\mathbb V').
\]
Note that the function on the right-hand side belongs to $L^1(0,T;\mathbb V')$. Hence
\[
\mathcal Mp'(t)-\mathcal Mp'(0)
=\mathcal M\int_0^t f(r)\,\dd r-\mathcal A\int_0^tp(r)\,\dd r
+\sum_{\nu=1}^{K}\int_0^t(g_\nu*\mathcal A_\nu p)(r)\,\dd r,
\quad t\in[0,T].
\]
Substituting $f$, the initial values of $p$, and $u'=p$ yields
\begin{equation}
\mathcal Mu''(t)+\mathcal Au(t)
-\sum_{\nu=1}^{K}(g_\nu*\mathcal A_\nu u)(t)=0.
\label{wp:eq:recovered-weak}
\end{equation}
The interchange of integrals is justified by $g_\nu\in L^1(0,T)$ and $p\in C([0,T];\mathbb V)$.
Thus $u$ is the unique weak solution of \eqref{eq:abstract-pvide-operator}.

Since $\mathcal A^{-1}:\mathbb V'\to \mathbb V$ is bounded by the Lax--Milgram theorem and $\mathcal A_\nu:\mathbb V\to \mathbb V'$ is continuous, the operators $\mathcal K_\nu:=\mathcal A^{-1}\mathcal A_\nu$ belong to $\mathcal L(\mathbb V)$. For $z\in D(\mathcal A_{\mathbb H})$, it follows from~\eqref{wp:eq:domain-inclusion} and the definitions of the associated operators that $\mathcal K_\nu z=\mathcal A_{\mathbb H}^{-1}\mathcal A_{\nu,\mathbb H}z$; combining this identity with~\eqref{wp:eq:common-domain} shows that $\mathcal K_\nu\in\mathcal L(D(\mathcal A_{\mathbb H}))$. Applying $\mathcal A^{-1}$ to~\eqref{wp:eq:recovered-weak} therefore yields
\begin{equation}\label{wp:eq:elliptic-volterra-recovery}
u(t)=-\mathcal A_{\mathbb H}^{-1}u''(t)
+\sum_{\nu=1}^{K}(g_\nu*\mathcal K_\nu u)(t).
\end{equation}
Since $u''\in C([0,T];\mathbb H)$, we have $-\mathcal A_{\mathbb H}^{-1}u''\in C([0,T];D(\mathcal A_{\mathbb H}))$.
Lemma~\ref{wp:lem:volterra}, applied in $D(\mathcal A_{\mathbb H})$ and in $\mathbb V$, therefore gives $u\in C([0,T];D(\mathcal A_{\mathbb H}))$ and
\begin{equation}\label{wp:u-bound}
\|u\|_{C([0,T];D(\mathcal A_{\mathbb H}))}
\le C\|\mathcal A_{\mathbb H}^{-1}u''\|_{C([0,T];D(\mathcal A_{\mathbb H}))}
\le C\|u''\|_{C([0,T];\mathbb H)}.
\end{equation}
Returning to~\eqref{wp:eq:recovered-weak} and recalling the definitions of $\mathcal A_{\mathbb H}$ and $\mathcal A_{\nu,\mathbb H}$, we deduce that
\[
 \mathcal M\left(u''(t)+\mathcal A_{\mathbb H}u(t)
 -\sum_{\nu=1}^{K}(g_\nu*\mathcal A_{\nu,\mathbb H}u)(t)\right)=0.
\]
The density of $\mathbb V$ in $\mathbb H$ implies \eqref{wp:eq:strong-equation}, hence $u$ is a strong solution.
Combining \eqref{wp:eq:velocity-bound} and \eqref{wp:u-bound} proves \eqref{wp:eq:strong-estimate}.
\end{proof}

\section{High-order regularity}\label{wp:sec:regularity}
High-order spatial regularity cannot be deduced solely from the nonnegativity and coercivity of the bilinear forms. It also requires a Hilbert scale compatible with the space $\mathbb V$ and the spatial operators in~\eqref{eq:abstract-pvide-operator}. In general, a Hilbert scale can be generated by the fractional powers of a positive self-adjoint operator without requiring its inverse to be compact (see~\cite[Sec.~8.4, pp.~210--214]{EnglHankeNeubauer1996}). However, to obtain an orthogonal direct sum decomposition of $\mathbb H$ into the eigenspaces of this operator and to construct the subsequent spectral Galerkin approximations, we additionally assume that its inverse is compact.

More precisely, let $\mathcal L_{\mathrm{sp}}$ be a densely defined self-adjoint operator on the Hilbert space $(\mathbb H,\mathfrak m)$ satisfying $\mathcal L_{\mathrm{sp}}\ge \mathcal I$. Then its inverse $\mathcal L_{\mathrm{sp}}^{-1}$ exists, is bounded and self-adjoint, and satisfies
$\|\mathcal L_{\mathrm{sp}}^{-1}\|_{\mathcal L(\mathbb H)}\le 1$ and
$0<\mathcal L_{\mathrm{sp}}^{-1}\le \mathcal I.$
Furthermore, if $\mathcal L_{\mathrm{sp}}^{-1}$ is compact, then $\mathbb H$ is separable. By the spectral theorem for compact self-adjoint operators \cite[Theorem~6.11, p.~167]{Brezis2011}, we have $\mathbb H=\bigoplus_{j=1}^{\infty}E_j,$ where each eigenspace
$E_j:=\ker(\mathcal L_{\mathrm{sp}}-\lambda_j\mathcal I)$
is finite-dimensional, $\{\lambda_j\}_{j\ge1}$ denotes the sequence of distinct eigenvalues arranged in increasing order, and $\mathcal P_j:\mathbb H\to E_j$ denotes the corresponding orthogonal projection.

For $r\ge0$, the fractional power
$\mathcal L_{\mathrm{sp}}^{r/2}:D(\mathcal L_{\mathrm{sp}}^{r/2})\to \mathbb H$
is defined by $\mathcal L_{\mathrm{sp}}^{r/2}z
:=\sum_{j=1}^{\infty}\lambda_j^{r/2}\mathcal P_jz$ and
\begin{equation}
\mathbb H_r
:=D(\mathcal L_{\mathrm{sp}}^{r/2})=\{z\in \mathbb H:\|z\|_{\mathbb H_r}<\infty\},
\qquad
\|z\|_{\mathbb H_r}^2
:=\|\mathcal L_{\mathrm{sp}}^{r/2}z\|_{\mathfrak m}^2
=\sum_{j=1}^{\infty}\lambda_j^r\|\mathcal P_jz\|_{\mathfrak m}^2.
\label{wp:eq:scale-spaces}
\end{equation}
In particular, $\mathbb H_0=\mathbb H$ and $\mathbb H_{r_2}\hookrightarrow\mathbb H_{r_1}$ whenever $0\le r_1<r_2$. For $J\in\N$, define the spectral truncation operator
\begin{equation}
\mathcal P_{\le J}:=\sum_{j=1}^{J}\mathcal P_j.
\label{wp:eq:spectral-block-projection}
\end{equation}
Then $\mathcal P_{\le J}\to\mathcal I$ strongly in every $\mathbb H_r$.

The above construction yields the Hilbert scale generated by $\mathcal L_{\mathrm{sp}}$ and its associated spectral truncation operators. To employ this scale in deriving high-order spatial regularity estimates for \eqref{eq:abstract-pvide-operator}, we further require compatibility with the space $\mathbb V$ and the bilinear forms appearing in \eqref{eq:abstract-pvide-operator}. Specifically, we require that $\mathbb V=D(\mathcal L_{\mathrm{sp}}^{1/2})$, with the norm induced by $\mathfrak a$ equivalent to $\|\mathcal L_{\mathrm{sp}}^{1/2}\cdot\|_{\mathfrak m}$. Moreover, each spectral projection $\mathcal P_j$ is required to be symmetric with respect to each bilinear form $\mathfrak a_\nu$, $\nu=0,\ldots,K$. We refer to these two requirements collectively as the common eigenspace invariance condition and impose them in the following assumption.

\begin{figure}[H]
  \centering
  \begin{tikzpicture}[x=0.51cm,y=-0.51cm,font=\small]
  \definecolor{blockone}{RGB}{42,126,117}
  \definecolor{blocktwo}{RGB}{69,117,173}
  \definecolor{blockthree}{RGB}{189,132,55}
  \definecolor{blockgrid}{RGB}{207,213,219}
  \definecolor{blockframe}{RGB}{134,145,155}
  \foreach \shift/\kind in {0/0,8.6/1,17.2/2}{
    \begin{scope}[shift={(\shift,0)}]
      \fill[white] (0,0) rectangle (6,6);
      \draw[blockgrid,line width=0.22pt,step=1] (0,0) grid (6,6);
      \draw[blockframe,line width=0.45pt] (0,0) rectangle (6,6);
      \foreach \start/\last/\dimblock/\idx/\blockcolor in
          {0/0/1/1/blockone,1/2/2/2/blocktwo,3/5/3/3/blockthree}{
        \pgfmathtruncatemacro{\endblock}{\last+1}
        \fill[\blockcolor!10] (\start,\start) rectangle (\endblock,\endblock);
        \foreach \i in {\start,...,\last}{
          \foreach \j in {\start,...,\last}{
            \ifnum\kind=0\relax
              \ifnum\i=\j\relax
                \fill[\blockcolor!49] (\i+0.10,\j+0.10) rectangle (\i+0.90,\j+0.90);
                \node[font=\scriptsize] at (\i+0.5,\j+0.5) {$\lambda_{\idx}$};
              \fi
            \else
              \ifnum\i=\j\relax
                \fill[\blockcolor!68] (\i+0.10,\j+0.10) rectangle (\i+0.90,\j+0.90);
              \else
                \pgfmathtruncatemacro{\tone}{35+15*mod(\i+\j+\kind,2)}
                \fill[\blockcolor!\tone] (\i+0.10,\j+0.10) rectangle (\i+0.90,\j+0.90);
              \fi
            \fi
          }
        }
        \draw[\blockcolor!80!black,line width=0.65pt]
          (\start,\start) rectangle (\endblock,\endblock);
      }
      \ifnum\kind=0\relax
        \node[font=\normalsize] at (3,-0.85) {$\mathcal L_{\mathrm{sp}}$};
        \node at (3,7.30) {Scalar blocks};
        \node[anchor=east,text=blockone!75!black] at (-0.18,0.5) {$E_1$};
        \node[anchor=east,text=blocktwo!75!black] at (-0.18,2) {$E_2$};
        \node[anchor=east,text=blockthree!75!black] at (-0.18,4.5) {$E_3$};
      \else
        \ifnum\kind=1\relax
          \node[font=\normalsize] at (3,-0.85) {$\mathcal A_{\mathbb H}$};
        \else
          \node[font=\normalsize] at (3,-0.85) {$\mathcal A_{\nu,\mathbb H}$};
        \fi
        \node at (3,7.30) {Symmetric blocks};
      \fi
      \node[text=blockframe] at (6.32,6.30) {$\ddots$};
    \end{scope}
  }
  \foreach \x/\idx/\blockcolor in {2.4/1/blockone,7.1/2/blocktwo,11.8/3/blockthree}{
    \fill[\blockcolor!49] (\x,8.48) rectangle (\x+0.48,8.96);
    \draw[\blockcolor!80!black,line width=0.45pt] (\x,8.48) rectangle (\x+0.48,8.96);
    \node[anchor=west,inner sep=1.5pt] at (\x+0.62,8.72) {$E_{\idx}$};
  }
  \draw[blockframe,line width=0.45pt,fill=white] (16.5,8.48) rectangle (16.98,8.96);
  \node[anchor=west,inner sep=1.5pt] at (17.12,8.72) {No inter-block coupling};
\end{tikzpicture}%
  \captionsetup{font=small}
  \caption{Schematic illustration of the common eigenspace invariance condition (here $\dim E_1=1$, $\dim E_2=2$, and $\dim E_3=3$). Blocks of the same color correspond to the same eigenspace; all off-diagonal blocks are zero. Shaded cells within each block indicate the admissible matrix structure, not specific numerical values.}
  \label{wp:fig:common-block-structure}
\end{figure}
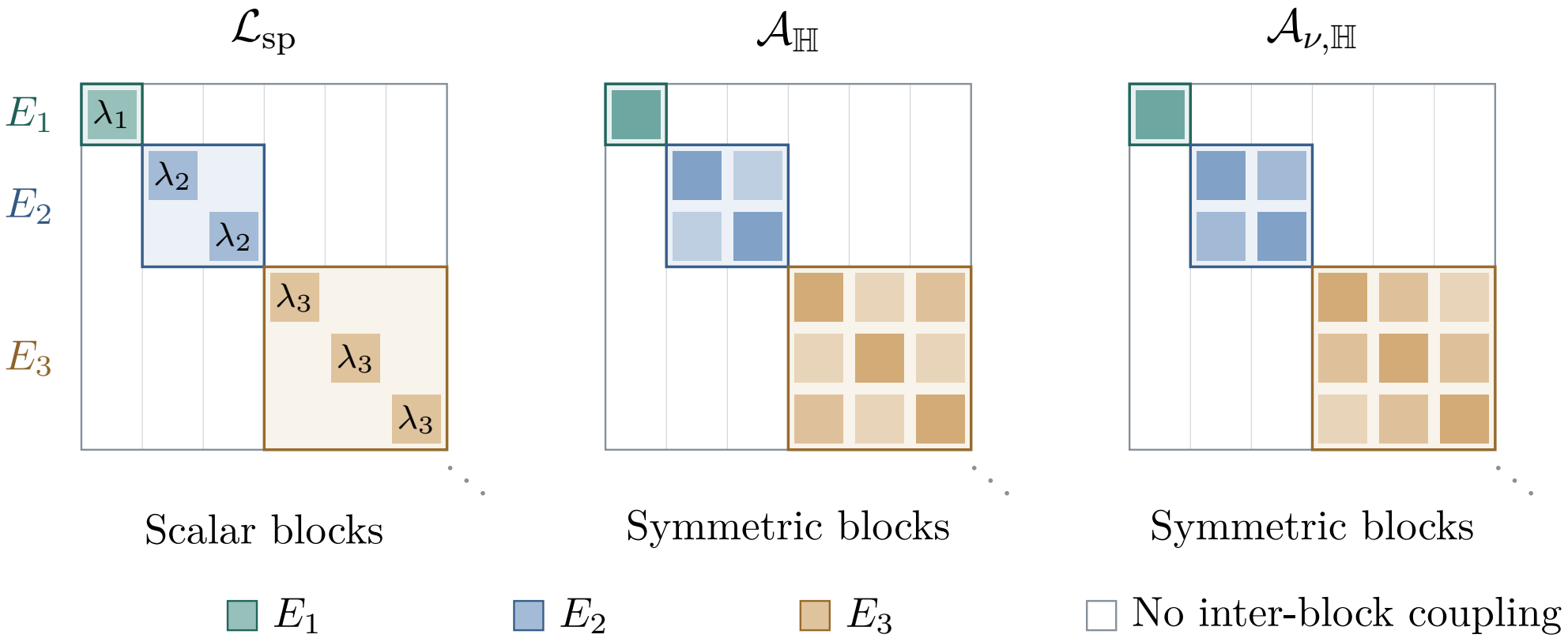

\begin{assumption}\label{wp:ass:common-scale}
There exists a self-adjoint linear operator $\mathcal L_{\mathrm{sp}}\ge\mathcal I$ on $(\mathbb H,\mathfrak m)$ with compact inverse such that
\begin{equation}
\mathbb V=D(\mathcal L_{\mathrm{sp}}^{1/2}),\qquad
c_{\mathrm{sp}}\|\mathcal L_{\mathrm{sp}}^{1/2}v\|_{\mathfrak m}^2
\le\mathfrak a(v,v)
\le C_{\mathrm{sp}}\|\mathcal L_{\mathrm{sp}}^{1/2}v\|_{\mathfrak m}^2,
\label{wp:eq:scale-equivalence}
\end{equation}
and, for $\nu=0,1,\ldots,K$, $j\in\N$, and $v,w\in \mathbb V$,
\begin{equation}
\mathfrak a_\nu(\mathcal P_jv,w)=\mathfrak a_\nu(v,\mathcal P_jw).
\label{wp:eq:block-invariance}
\end{equation}
\end{assumption}
\begin{remark}\label{wp:rem:scale-spectral}
\begin{enumerate}[label=\rm(\arabic*),leftmargin=*]
\item Condition \eqref{wp:eq:scale-equivalence} implies $\mathbb H_1=\mathbb V$ and $\|\cdot\|_{\mathbb H_1}\asymp\|\cdot\|_{\mathbb V}$.
\item Condition \eqref{wp:eq:block-invariance} implies that distinct eigenspaces are mutually orthogonal with respect to each bilinear form \(\mathfrak a_\nu\), that is,
\begin{equation*}
\mathfrak a_\nu(z_i,z_j)=0,
\qquad
z_i\in E_i,\quad z_j\in E_j,\quad i\ne j,
\quad \nu=0,\ldots,K.
\end{equation*}
Consequently, the spatial operators do not couple distinct eigenspaces, while they are not required to commute with one another when restricted to the same eigenspace.
{
Figure~\ref{wp:fig:common-block-structure} illustrates this structure: on each $E_j$, $\mathcal L_{\mathrm{sp}}$ acts as the scalar operator $\lambda_j\mathcal I|_{E_j}$, whereas the corresponding matrix blocks of $\mathcal A_{\mathbb H}$ and $\mathcal A_{\nu,\mathbb H}$ may be nondiagonal symmetric matrices (see the proof of Lemma~\ref{wp:lem:scale-operators}). Thus $\mathcal L_{\mathrm{sp}}^{r/2}$ merely applies the scalar weight $\lambda_j^{r/2}$ to each eigenspace without changing the coupling within it, which facilitates the subsequent high-order spatial energy estimates.
}
\item In the next section, we construct $\mathcal L_{\rm sp}$ for the concrete models and verify compactness of its inverse, as well as~\eqref{wp:eq:scale-equivalence} and~\eqref{wp:eq:block-invariance}.
\end{enumerate}
\end{remark}

We next derive the properties of the spatial operators in~\eqref{eq:abstract-pvide-operator} under Assumption~\ref{wp:ass:common-scale}.
\begin{lemma}\label{wp:lem:scale-operators}
Under Assumption~\ref{wp:ass:common-scale}, for every $r\ge0$,
\begin{equation}
D(\mathcal A_{\mathbb H})=\mathbb H_2,\qquad
\mathbb H_{r+2}\subset D(\mathcal A_{\nu,\mathbb H}),\quad\nu=1,\ldots,K.
\label{wp:eq:AH-domain-scale}
\end{equation}
In particular, the domain compatibility condition \eqref{wp:ass:domain} holds.
Moreover, $\mathcal A_{\mathbb H},\mathcal A_{\nu,\mathbb H}:\mathbb H_{r+2}\to\mathbb H_r$ are bounded linear operators satisfying
\begin{equation}
\|\mathcal A_{\mathbb H}z\|_{\mathbb H_r}
+\sum_{\nu=1}^{K}\|\mathcal A_{\nu,\mathbb H}z\|_{\mathbb H_r}
\le C\|z\|_{\mathbb H_{r+2}},\qquad z\in\mathbb H_{r+2}.
\label{wp:eq:scale-map}
\end{equation}
\end{lemma}
\begin{proof}
We first show that each $E_j$ is invariant under $\mathcal A_{\mathbb H}$ and $\mathcal A_{\nu,\mathbb H}$, and then bound the eigenvalues of $\mathcal A_{\nu,\mathbb H}|_{E_j}$ and $\mathcal A_{\mathbb H}|_{E_j}$. Fix $j\in\mathbb N$ and $\nu\in\{1,\ldots,K\}$. For any $z\in E_j$, consider the continuous linear functional $F_z:E_j\to\mathbb R$ given by $F_z(w):=\mathfrak a_\nu(z,w)$. By the Riesz representation theorem, there exists a unique $y_z\in E_j$ such that
\[
\mathfrak m(y_z,w)=\mathfrak a_\nu(z,w),\qquad w\in E_j.
\]
We may therefore define a linear operator on $E_j$ by $A_{\nu,j}z:=y_z$. For any $w\in \mathbb V$,~\eqref{wp:eq:block-invariance} gives
\[
\mathfrak a_\nu(z,w)
=\mathfrak a_\nu(\mathcal P_jz,w)
=\mathfrak a_\nu(z,\mathcal P_jw)
=\mathfrak m(A_{\nu,j}z,w).
\]
It follows that $z\in D(\mathcal A_{\nu,\mathbb H})$ and
$\mathcal A_{\nu,\mathbb H}z=A_{\nu,j}z$. Hence $E_j\subset D(\mathcal A_{\nu,\mathbb H})$ and $\mathcal A_{\nu,\mathbb H}E_j\subset E_j$.
The same argument gives $E_j\subset D(\mathcal A_{\mathbb H})$ and $\mathcal A_{\mathbb H}E_j\subset E_j$. By symmetry of $\mathfrak a$ and $\mathfrak a_\nu$, the restrictions $\mathcal A_{\nu,\mathbb H}|_{E_j}$ and $\mathcal A_{\mathbb H}|_{E_j}$ are symmetric operators.
On $E_j$, \eqref{wp:eq:scale-equivalence} gives
$c_{\mathrm{sp}}\lambda_j\mathcal I\preceq\mathcal A_{\mathbb H}|_{E_j}\preceq C_{\mathrm{sp}}\lambda_j\mathcal I$.
Since $0\le\mathfrak a_\nu\le\mathfrak a$, it follows that
\begin{equation}\label{ineq:A_nu_A_E}
\|\mathcal A_{\nu,\mathbb H}z\|_{\mathfrak m}\le C\lambda_j\|z\|_{\mathfrak m},\quad
\|\mathcal A_{\mathbb H}z\|_{\mathfrak m}\le C\lambda_j\|z\|_{\mathfrak m},\quad z\in E_j.
\end{equation}

Let $z\in\mathcal P_{\le J}\mathbb H=\bigoplus_{j=1}^JE_j$, and write $z=\sum_{j=1}^Jz_j$ with $z_j:=\mathcal P_jz$.
For every $r\ge0$, we have $z\in\mathbb H_{r+2}$, and the projections commute with the spatial operators on this finite-dimensional space.
Equation~\eqref{ineq:A_nu_A_E} therefore gives
\begin{equation}\label{ineq:A_nu_A_PJ}
\|\mathcal A_{\nu,\mathbb H}z\|_{\mathbb H_r}^2
\le C\sum_{j=1}^{J}\lambda_j^{r+2}\|z_j\|_{\mathfrak m}^2
\le C\|z\|_{\mathbb H_{r+2}}^2,\qquad
\|\mathcal A_{\mathbb H}z\|_{\mathbb H_r}^2\le C\|z\|_{\mathbb H_{r+2}}^2.
\end{equation}

Now let $z\in\mathbb H_{r+2}$. Since $\mathcal P_{\le J}\to\mathcal I$ strongly in $\mathbb H_{r+2}$, estimate~\eqref{ineq:A_nu_A_PJ} shows that $\{\mathcal A_{\nu,\mathbb H}\mathcal P_{\le J}z\}_{J\ge1}$ ($\nu=1,\ldots,K$) and $\{\mathcal A_{\mathbb H}\mathcal P_{\le J}z\}_{J\ge1}$ are Cauchy sequences in $\mathbb H_r$. Denoting their limits in $\mathbb H_r$ by $f_\nu$ and $f$, respectively, the definitions of $\mathcal A_{\nu,\mathbb H}$ and $\mathcal A_{\mathbb H}$ give
\[
\mathfrak m(\mathcal A_{\nu,\mathbb H}\mathcal P_{\le J}z,w)=\mathfrak a_\nu(\mathcal P_{\le J}z,w),\quad
\mathfrak m(\mathcal A_{\mathbb H}\mathcal P_{\le J}z,w)=\mathfrak a(\mathcal P_{\le J}z,w),\quad w\in \mathbb V.
\]
Letting $J\to\infty$ and invoking $\mathbb H_{r+2}\hookrightarrow\mathbb H_1=\mathbb V$ give $f_\nu=\mathcal A_{\nu,\mathbb H}z$ ($\nu=1,\ldots,K$) and $f=\mathcal A_{\mathbb H}z$. This shows that $\mathbb H_{r+2}\subset D(\mathcal A_{\nu,\mathbb H})\cap D(\mathcal A_{\mathbb H})$, while~\eqref{wp:eq:scale-map} follows upon passing to the limit in~\eqref{ineq:A_nu_A_PJ}.

It remains to prove that $D(\mathcal A_{\mathbb H})=\mathbb H_2$. Since the inclusion $\mathbb H_2\subset D(\mathcal A_{\mathbb H})$ has already been established, we only need to verify the reverse inclusion. Using the lower bound $c_{\mathrm{sp}}\lambda_j\mathcal I\preceq\mathcal A_{\mathbb H}|_{E_j}$, we have for any $z\in D(\mathcal A_{\mathbb H})$ that
\[
\|\mathcal A_{\mathbb H}z\|_{\mathfrak m}^2
=\sum_{j=1}^{\infty}\|\mathcal A_{\mathbb H}\mathcal P_jz\|_{\mathfrak m}^2
\ge c_{\mathrm{sp}}^2\sum_{j=1}^{\infty}\lambda_j^2\|\mathcal P_jz\|_{\mathfrak m}^2
=c_{\mathrm{sp}}^2\|z\|_{\mathbb H_2}^2.
\]
Thus $z\in\mathbb H_2$, which proves \eqref{wp:eq:AH-domain-scale}.
\end{proof}
\begin{remark}
Estimate~\eqref{wp:eq:scale-map} shows that the spatial operators $\mathcal A_{\mathbb H}$ and $\mathcal A_{\nu,\mathbb H}$ lower the spatial regularity index by two, {just as second-order differential operators do}. This does not mean, however, that the spatial operators must be second-order differential operators. In the viscoelastic plate example, $\mathcal A_{\mathbb H}=\Delta^2$, whereas in the Cole--Cole Maxwell equation, $\mathcal A_{\mathbb H}$ is the double-curl operator.
\end{remark}

Brunner, Pedas, and Vainikko use the scalar spaces $C^{m,\nu}(0,T]$, with $m\ge1$ and $\nu<1$, to describe the behavior of functions and their derivatives near the origin (see \cite[Eqs.~(2.1)--(2.3)]{BrunnerPedasVainikko2001}).
Following this approach, define the weight function
\begin{equation}\label{wp:eq:chi-alpha}
\chi_\theta(t):=
\begin{cases}
1,&\theta<0,\\
1+|\log t|,&\theta=0,\\
t^{-\theta},&\theta>0,
\end{cases}
\qquad0<t\le T,
\end{equation}
whose three cases correspond to boundedness, logarithmic growth, and algebraic growth near $t=0$, respectively. To adapt this framework to our abstract setting, we extend the scalar spaces to Banach-space-valued functions and allow an arbitrary real weight parameter $\beta\in\R$; in particular, values $\beta\ge1$ will be needed later to describe the spaces in which sequences of derivatives are Cauchy.
\begin{definition}\label{wp:def:weighted}
For a Banach space $E$, $m\in\N_0$, and $\beta\in\R$, define
\begin{equation}\label{wp:eq:weighted-space-norm}
\begin{gathered}
\|f\|_{m,\beta}:=\max_{0\le j\le m}\sup_{0<t\le T}
\frac{\|f^{(j)}(t)\|_E}{\chi_{\beta+j-1}(t)},\\
C^{m,\beta}((0,T];E):=\bigl\{f\in C^m((0,T];E):\|f\|_{m,\beta}<\infty\bigr\}.
\end{gathered}
\end{equation}
Then $\bigl(C^{m,\beta}((0,T];E),\|\cdot\|_{m,\beta}\bigr)$ is a Banach space.
\end{definition}

When the kernel $g$ is weakly singular, repeatedly differentiating $g*f$ directly generates boundary terms involving $g^{(j)}(0+)$, which are generally singular at the origin. To circumvent this difficulty, the following lemma establishes weighted bounds for the high-order derivatives of $g*f$ near $t=0$.
\begin{lemma}\label{wp:lem:high-convolution}
Let $E$ be a Banach space, $n\in\N$, and $\alpha<1$.
Suppose that $g\in C^{n-1,\alpha+1}((0,T];\R)$, that is, $g\in C^{n-1}((0,T])$ and
\begin{equation}
|g^{(j)}(t)|\le C\chi_{\alpha+j}(t),\qquad
0<t\le T,\quad j=0,\ldots,n-1.
\label{wp:eq:high-conv-kernel-assumption}
\end{equation}
Suppose also that $f\in C^1([0,T];E)\cap C^n((0,T];E)$ and
\begin{equation}
\|f^{(j)}(t)\|_E\le C\chi_{\alpha+j-3}(t),\qquad
0<t\le T,\quad j=0,\ldots,n.
\label{wp:eq:high-conv-f-assumption}
\end{equation}
Then $g*f\in C^n((0,T];E)$, with
\begin{equation}
\|(g*f)^{(n)}(t)\|_E\le C\chi_{\alpha+n-1}(t),\qquad0<t\le T.
\label{wp:eq:high-convolution}
\end{equation}
The constant $C$ depends on $n$, $\alpha$, $T$, $\|g\|_{L^1(0,T)}$, and the constants in \eqref{wp:eq:high-conv-kernel-assumption} and \eqref{wp:eq:high-conv-f-assumption}, but is independent of the dimension of $E$.
\end{lemma}
\begin{proof}
Since $\alpha<1$, condition~\eqref{wp:eq:high-conv-kernel-assumption} implies that $g\in L^1(0,T)$. Setting $G(t):=\int_0^t g(s)\,\dd s$, substituting $f(s)=f(0)+\int_0^s f'(r)\,\dd r$, and interchanging the order of integration yield $g*f=Gf(0)+G*f'$. Differentiating with respect to $t$ gives
\begin{equation}\label{wp:eq:conv-first}
(g*f)'(t)=g(t)f(0)+(g*f')(t),\qquad t>0.
\end{equation}
For $n=1$, the desired estimate~\eqref{wp:eq:high-convolution} (as well as $g*f\in C^1((0,T];E)$) follows directly from~\eqref{wp:eq:conv-first} together with the boundedness of $f'$, condition~\eqref{wp:eq:high-conv-kernel-assumption}, and $g\in L^1(0,T)$.

Let $n\ge2$ and set $f_1:=f'$.
Assume that the result~\eqref{wp:eq:high-convolution} holds for $n-1$. We now consider the case $n$. Differentiating~\eqref{wp:eq:conv-first} $n-1$ times gives
\begin{equation}
(g*f)^{(n)}(t)=g^{(n-1)}(t)f(0)+(g*f_1)^{(n-1)}(t).
\label{wp:eq:high-conv-first-reduction}
\end{equation}
By~\eqref{wp:eq:high-conv-kernel-assumption}, the first term on the right-hand side satisfies
\[
\|g^{(n-1)}(t)f(0)\|_E\le C\chi_{\alpha+n-1}(t),\qquad0<t\le T.
\]
To estimate the second term, split the convolution at $t/2$:
\begin{equation}
(g*f_1)(t)
=\int_0^{t/2}g(t-s)f_1(s)\,\dd s
+\int_0^{t/2}g(s)f_1(t-s)\,\dd s.
\label{wp:eq:split-convolution}
\end{equation}
The argument of $g$ in the first integral and that of $f_1$ in the second integral stay away from zero for fixed $t>0$.
Differentiating
~\eqref{wp:eq:split-convolution} $n-1$ times and applying the Leibniz rule gives
\begin{equation}
\begin{aligned}
(g*f_1)^{(n-1)}(t)
={}&\int_0^{t/2}g^{(n-1)}(t-s)f_1(s)\,\dd s
+\int_0^{t/2}g(s)f_1^{(n-1)}(t-s)\,\dd s\\
&+\sum_{a+b=n-2}c_{a,b}^{(n-1)}g^{(a)}(t/2)f_1^{(b)}(t/2),
\end{aligned}
\label{wp:eq:split-derivatives}
\end{equation}
where $c_{a,b}^{(n-1)}$ depends only on $n$, $a$, and $b$.
The first term on the right-hand side is estimated using $f_1\in C([0,T];E)$ and
~\eqref{wp:eq:high-conv-kernel-assumption}:
\[
\left\|\int_0^{t/2}g^{(n-1)}(t-s)f_1(s)\,\dd s\right\|_E
\le C\chi_{\alpha+n-1}(t).
\]
The second term is estimated using $g\in L^1(0,T)$ and
~\eqref{wp:eq:high-conv-f-assumption}:
\[
\left\|\int_0^{t/2}g(s)f_1^{(n-1)}(t-s)\,\dd s\right\|_E
\le C\chi_{\alpha+n-3}(t)\le C\chi_{\alpha+n-1}(t).
\]
Finally, we estimate the third term in~\eqref{wp:eq:split-derivatives}. By the definition of the weight function~\eqref{wp:eq:chi-alpha}, one can directly verify that
\begin{equation}
\chi_{\alpha+a}(t)\chi_{\alpha+b-2}(t)
\le C_T\chi_{\alpha+n-1}(t),\qquad0<t\le T.
\label{wp:eq:chi-product-bound}
\end{equation}
Indeed, since $a+b=n-2$ and $\alpha<1$, the sum of the two indices on the left-hand side satisfies $(\alpha+a)+(\alpha+b-2)=2\alpha+n-4<\alpha+n-1$, so comparing the powers of $t$ gives~\eqref{wp:eq:chi-product-bound} directly; whenever an index is zero, the bound $1+|\log t|\le C_{\epsilon,T}t^{-\epsilon}$ with $\epsilon>0$ sufficiently small absorbs the logarithmic factor into the right-hand side. Combining~\eqref{wp:eq:high-conv-kernel-assumption}, \eqref{wp:eq:high-conv-f-assumption}, and~\eqref{wp:eq:chi-product-bound} shows that the third term in~\eqref{wp:eq:split-derivatives} also obeys the bound in~\eqref{wp:eq:high-convolution}. Consequently, all three terms on the right-hand side of~\eqref{wp:eq:split-derivatives} satisfy the estimate in~\eqref{wp:eq:high-convolution}, which together with~\eqref{wp:eq:high-conv-first-reduction} yields~\eqref{wp:eq:high-convolution} for $n$ and completes the induction.
\end{proof}

Combining the preceding auxiliary lemmas, we now establish the high-order spatial and temporal regularity of solutions to~\eqref{eq:abstract-pvide-operator}.
\begin{theorem}\label{wp:thm:spatial-high}\label{wp:thm:weighted-high}
Let $q\ge1$ be an integer, $u_0\in\HH_q$, and $u_1\in\HH_{q-1}$.
Set $\mathcal D_q:=\|u_0\|_{\HH_q}+\|u_1\|_{\HH_{q-1}}$ and suppose that Assumption~\ref{wp:ass:common-scale} holds.

\textup{(i)}~\textbf{Spatial regularity.}
Equation~\eqref{eq:abstract-pvide-operator} has a unique weak solution satisfying
\begin{equation}\label{wp:eq:spatial-high}
u\in C([0,T];\HH_q)\cap C^1([0,T];\HH_{q-1}),\quad
\sup_{0\le t\le T}\bigl(\|u(t)\|_{\HH_q}+\|u'(t)\|_{\HH_{q-1}}\bigr)\le C\mathcal D_q.
\end{equation}

\textup{(ii)}~\textbf{Time regularity.}
Suppose further that $q\ge2$ and that there exist $m\in\N_0$ and $\alpha<1$ such that $g_\nu\in C^{m,\alpha+1}((0,T];\R)$ for $\nu=1,\ldots,K$.
Equivalently, $g_\nu\in C^m((0,T])$ and there is a constant $C_g>0$ such that
\begin{equation}\label{wp:eq:kernel-weighted-derivatives}\equationlabelalias{wp:ass:kernel-weighted}
|g_\nu^{(j)}(t)|\le C_g\chi_{\alpha+j}(t),\quad
0<t\le T,\quad j=0,\ldots,m,\quad\nu=1,\ldots,K.
\end{equation}
Set $r_*:=\min\{q,m+3\}$.
Then \eqref{eq:abstract-pvide-operator} has a unique strong solution satisfying
\begin{equation}\label{wp:eq:rstar-Dq}
\begin{gathered}
u^{(j)}\in\begin{cases}
C([0,T];\HH_{q-j}),&j=0,1,2,\\
C((0,T];\HH_{q-j}),&j=3,\ldots,r_*,
\end{cases}\\
\|u^{(j)}(t)\|_{\HH_{q-j}}\le C\mathcal D_q\chi_{\alpha+j-3}(t),\quad
0<t\le T,\quad j=0,\ldots,r_*.
\end{gathered}
\end{equation}
\end{theorem}
\begin{proof}
\textbf{Spectral Galerkin approximation and spatial regularity.}
For $J\in\N$, consider the initial value problem in $\mathbb V^{[J]}:=\mathcal P_{\le J}\mathbb H$:
\begin{equation}\label{wp:eq:finite-dimensional-volterra}
\begin{gathered}
u_{tt}^{[J]}+\mathcal A_{\mathbb H}u^{[J]}
-\sum_{\nu=1}^{K}g_\nu*\mathcal A_{\nu,\mathbb H}u^{[J]}=0,\quad
u^{[J]}(0)=\mathcal P_{\le J}u_0,\quad
u_t^{[J]}(0)=\mathcal P_{\le J}u_1.
\end{gathered}
\end{equation}
Integrating twice in time gives a finite-dimensional Volterra equation of the second kind with continuous kernels.
Lemma~\ref{wp:lem:volterra} gives a unique solution $u^{[J]}\in C([0,T];\mathbb V^{[J]})$, and \eqref{wp:eq:finite-dimensional-volterra} then gives $u^{[J]}\in C^2([0,T];\mathbb V^{[J]})$.
By the $\mathfrak m$-orthogonality of the spectral projections $\{\mathcal P_j\}_{j\ge1}$ in~\eqref{wp:eq:spectral-block-projection} together with~\eqref{wp:eq:block-invariance} summed over $j=1,\ldots,J$, the spectral truncation operator $\mathcal P_{\le J}$ is symmetric with respect to both $\mathfrak m$ and $\mathfrak a_\nu$ ($\nu=0,1,\ldots,K$). Thus,
\begin{align*}
\mathfrak m(u_{tt}^{[J]},w)
=\mathfrak m(u_{tt}^{[J]},\mathcal P_{\le J}w),\quad
\mathfrak a_\nu(u^{[J]},w)
=\mathfrak a_\nu(u^{[J]},\mathcal P_{\le J}w),\quad\nu=0,1,\ldots,K.
\end{align*}
Hence, $u^{[J]}$ satisfies the homogeneous weak problem~\eqref{wp:eq:weak-test} (i.e., with $f=0$). Since $\mathcal L_{\mathrm{sp}}^{(q-1)/2}$ acts as scalar multiplication by $\lambda_j^{(q-1)/2}$ on each $E_j$, its restriction to $\mathbb V^{[J]}$ coincides with $\sum_{j=1}^J \lambda_j^{(q-1)/2}\mathcal P_j$ and is therefore symmetric with respect to $\mathfrak m$ and $\mathfrak a_\nu$ ($\nu=0,1,\ldots,K$). Because $\mathcal L_{\mathrm{sp}}^{(q-1)/2}$ also commutes with time differentiation, $\mathcal L_{\mathrm{sp}}^{(q-1)/2}u^{[J]}$ solves the same homogeneous weak problem~\eqref{wp:eq:weak-test}. Applying~\eqref{wp:eq:weak-energy} (with $t_1=0$ and $t_2=t$) from Theorem~\ref{wp:thm:weak} to $\mathcal L_{\mathrm{sp}}^{(q-1)/2}u^{[J]}$ yields
\[
\mathcal H\bigl(\mathcal L_{\mathrm{sp}}^{(q-1)/2}u^{[J]}\bigr)(t)
\le \mathcal H\bigl(\mathcal L_{\mathrm{sp}}^{(q-1)/2}u^{[J]}\bigr)(0),
\qquad 0\le t\le T,
\]
which, combined with~\eqref{wp:eq:coercivity} and~\eqref{wp:eq:scale-equivalence}, gives
\begin{equation}\label{wp:eq:high-energy-J}
\sup_{0\le t\le T}
\bigl(\|u^{[J]}(t)\|_{\HH_q}+\|u_t^{[J]}(t)\|_{\HH_{q-1}}\bigr)
\le C\mathcal D_q,
\end{equation}
where $C$ is independent of $J$.
For $J>I$, set $e_{J,I}:=u^{[J]}-u^{[I]}$.
Applying~\eqref{wp:eq:high-energy-J} to $e_{J,I}$ gives
\begin{equation}\label{wp:eq:high-tail}
\begin{aligned}
\|e_{J,I}\|_{C([0,T];\HH_q)}
+\|\partial_te_{J,I}\|_{C([0,T];\HH_{q-1})}
\le C\sum_{k=0}^{1}
\|(\mathcal P_{\le J}-\mathcal P_{\le I})u_k\|_{\HH_{q-k}}
\to0\quad(I,J\to\infty).
\end{aligned}
\end{equation}
Thus $\{u^{[J]}\}$ is a Cauchy sequence in
$C([0,T];\mathbb H_q)\cap C^1([0,T];\mathbb H_{q-1})$. Since $\mathbb H_q\hookrightarrow\mathbb H_{q-1}$, there exists a unique $u\in C([0,T];\mathbb H_q)\cap C^1([0,T];\mathbb H_{q-1})$ such that $u^{[J]}\to u$ in this space.
Passing to the limit in the weak equation shows that $u$ is the unique weak solution of \eqref{eq:abstract-pvide-operator}.
Taking the limit in \eqref{wp:eq:high-energy-J} proves \eqref{wp:eq:spatial-high}.
Under the additional assumptions in part~(ii), we next use induction to show that $u^{[J]}$ satisfies~\eqref{wp:eq:rstar-Dq}, and then pass to the limit to obtain the same estimate for $u$.

\textbf{Estimates for high-order time derivatives.}
For $q\ge2$, equation~\eqref{wp:eq:scale-map} gives
\[
\mathcal A_{\mathbb H}u^{[J]},\mathcal A_{\nu,\mathbb H}u^{[J]}
\in C([0,T];\HH_{q-2}),\qquad\nu=1,\ldots,K.
\]
Combining~\eqref{wp:eq:finite-dimensional-volterra} with~\eqref{wp:eq:high-energy-J} yields $\|u^{[J]}_{tt}\|_{C([0,T];\mathbb H_{q-2})}\le C\mathcal D_q$.
Thus $u^{[J]}$ satisfies~\eqref{wp:eq:rstar-Dq} for $j=0,1,2$.
Let $3\le k\le r_*$. Assume inductively that $u^{[J]}$ satisfies~\eqref{wp:eq:rstar-Dq} for $j=0,\ldots,k-1$. The inductive step for $j=k$ proceeds by differentiating~\eqref{wp:eq:finite-dimensional-volterra} $k-2$ times: invoking Lemma~\ref{wp:lem:high-convolution} ensures that the last two terms on the left-hand side admit $k-2$ derivatives obeying the required bounds, thereby establishing the existence of \((u^{[J]})^{(k)}\) and the corresponding estimate.

For $\nu=1,\ldots,K$, set $f_\nu(t):=\mathcal A_{\nu,\mathbb H}u^{[J]}(t)$ and $f(t):=\mathcal A_{\mathbb H}u^{[J]}(t)$.
For $0\le r\le k-2$, the induction hypothesis and \eqref{wp:eq:scale-map} give
$f^{(r)}(t)=\mathcal A_{\mathbb H}(u^{[J]})^{(r)}(t)$ and
$f_\nu^{(r)}(t)=\mathcal A_{\nu,\mathbb H}(u^{[J]})^{(r)}(t)\in\HH_{q-r-2}$.
Since $q-r-2\ge q-k$, we have $\HH_{q-r-2}\hookrightarrow\HH_{q-k}$, and hence
\begin{equation}
\|f_\nu^{(r)}(t)\|_{\HH_{q-k}}
\le\|\mathcal A_{\nu,\mathbb H}(u^{[J]})^{(r)}(t)\|_{\HH_{q-r-2}}
\le C\|(u^{[J]})^{(r)}(t)\|_{\HH_{q-r}}
\le C\mathcal D_q\chi_{\alpha+r-3}(t).
\label{wp:eq:fnu-weight-bound}
\end{equation}
Similarly,
\begin{equation}
\|f^{(k-2)}(t)\|_{\HH_{q-k}}
\le C\mathcal D_q\chi_{\alpha+k-5}(t)
\le C\mathcal D_q\chi_{\alpha+k-3}(t),\quad
f\in C^{k-2}((0,T];\HH_{q-k}).
\label{wp:eq:f-weight-bound}
\end{equation}
Apply Lemma~\ref{wp:lem:high-convolution} with $E=\HH_{q-k}$ and $n=k-2$.
Since $k\le m+3$, the assumptions~\eqref{wp:eq:high-conv-kernel-assumption} and~\eqref{wp:eq:high-conv-f-assumption} follow from \eqref{wp:ass:kernel-weighted} and \eqref{wp:eq:fnu-weight-bound}.
Thus $g_\nu*f_\nu\in C^{k-2}((0,T];\HH_{q-k})$, $\nu=1,\ldots,K$ and
\begin{equation}
\left\|\frac{\dd^{k-2}}{\dd t^{k-2}}
(g_\nu*\mathcal A_{\nu,\mathbb H}u^{[J]})(t)\right\|_{\HH_{q-k}}
\le C\mathcal D_q\chi_{\alpha+k-3}(t).
\label{wp:eq:conv-kminus2-bound}
\end{equation}
Equation~\eqref{wp:eq:finite-dimensional-volterra} then implies $u^{[J]}\in C^k((0,T];\mathbb H_{q-k})$, with
\[
(u^{[J]})^{(k)}(t)
=-\mathcal A_{\mathbb H}(u^{[J]})^{(k-2)}(t)
+\sum_{\nu=1}^{K}\frac{\dd^{k-2}}{\dd t^{k-2}}
(g_\nu*\mathcal A_{\nu,\mathbb H}u^{[J]})(t).
\]
Combining~\eqref{wp:eq:f-weight-bound} and~\eqref{wp:eq:conv-kminus2-bound} completes the inductive step, establishing~\eqref{wp:eq:rstar-Dq} for $u^{[J]}$ with a constant independent of $J$. Applying this estimate to $e_{J,I}=u^{[J]}-u^{[I]}$ yields
\begin{equation}
\max_{0\le j\le r_*}\sup_{0<t\le T}
\frac{\|e_{J,I}^{(j)}(t)\|_{q-j}}{\chi_{\alpha+j-3}(t)}
\le C\left(
\|(\mathcal P_{\le J}-\mathcal P_{\le I})u_0\|_q
+\|(\mathcal P_{\le J}-\mathcal P_{\le I})u_1\|_{q-1}\right).
\label{wp:eq:high-cauchy}
\end{equation}
Consequently, for each $j\le r_*$,
$\{(u^{[J]})^{(j)}\}_J$ is a Cauchy sequence in $C^{0,\alpha+j-2}((0,T];\mathbb H_{q-j})$.

Fix $\delta\in(0,T)$ and denote the limit of $\{(u^{[J]})^{(j)}\}_J$ in $C([\delta,T];\HH_{q-j})$ by $v_j$, where $v_0:=u$.
For $0\le j\le r_*-1$, the embedding $\HH_{q-j}\hookrightarrow\HH_{q-j-1}$ shows that
$ (u^{[J]})^{(j)}(t)=\int_\delta^t(u^{[J]})^{(j+1)}(s)\,\dd s+(u^{[J]})^{(j)}(\delta)$
holds in $\HH_{q-j-1}$.
Passing to the limit gives $v_j(t)=\int_\delta^t v_{j+1}(s)\,\dd s+v_j(\delta)$, hence $v_j'=v_{j+1}$.
Since $v_0=u$ and $v_1=u'$, we obtain $v_j=u^{(j)}$ for $j=0,\ldots,r_*$.
Letting $J\to\infty$ in the estimates \eqref{wp:eq:rstar-Dq} for $u^{[J]}$ and then $\delta\downarrow0$ gives \eqref{wp:eq:rstar-Dq}.
Finally, Lemma~\ref{wp:lem:scale-operators} yields the domain compatibility
condition~\eqref{wp:ass:domain} and Theorem~\ref{wp:thm:strong} identifies $u$ as the strong solution of \eqref{eq:abstract-pvide-operator}.
\end{proof}

\section{Applications}\label{wp:sec:applications}
Both the viscoelastic plate equation and the Cole--Cole Maxwell system involve a single memory kernel ($K=1$), satisfy $\mathfrak a_0=0$, and feature a compact embedding $\mathbb V\hookrightarrow \mathbb H$. In this case, the operator $\mathcal L_{\mathrm{sp}}$ required in Assumption~\ref{wp:ass:common-scale} can be constructed directly, as recorded in the following lemma.
\begin{lemma}\label{lem:proportional}
Suppose that $\mathbb V$ is compactly embedded in $\mathbb H$, $K=1$, $\mathfrak a_0=0$, and $\mathfrak a_1=\mathfrak a$.
Then $\mathcal L_{\mathrm{sp}}:=\mathcal I+\mathcal A_{\mathbb H}$ satisfies Assumption~\ref{wp:ass:common-scale}, and the domain compatibility condition \eqref{wp:ass:domain} holds.
\end{lemma}
\begin{proof}
Since $\mathcal A_{1,\mathbb H}=\mathcal A_{\mathbb H}$, condition~\eqref{wp:eq:domain-inclusion} holds.
By Proposition~\ref{prop:Ah_Auh}, $\mathcal A_{\mathbb H}^{-1}:\mathbb H\to \mathbb V$ is continuous.
Compactness of $\mathbb V\hookrightarrow \mathbb H$ therefore implies that $\mathcal A_{\mathbb H}^{-1}$ is a compact, positive, self-adjoint operator on $(\mathbb H,\mathfrak m)$.
In particular, $\mathbb H$ is separable.
Let $\{\theta_j\}_{j\ge1}$ be the distinct positive eigenvalues of $\mathcal A_{\mathbb H}$, arranged in increasing order.
Then $\mathbb H=\bigoplus_{j=1}^\infty F_j$, where $F_j:=\ker(\theta_j\mathcal I-\mathcal A_{\mathbb H})$.
Let $\mathcal Q_j:\mathbb H\to F_j$ be the orthogonal projection, and define $\mathcal A_{\mathbb H}^{1/2}:D(\mathcal A_{\mathbb H}^{1/2})\to \mathbb H$ by
$\mathcal A_{\mathbb H}^{1/2}z:=\sum_{j=1}^\infty\theta_j^{1/2}\mathcal Q_jz$, with
\[
D(\mathcal A_{\mathbb H}^{1/2}):=\left\{z\in \mathbb H:\sum_{j=1}^\infty\theta_j\|\mathcal Q_jz\|_{\mathfrak m}^2<\infty\right\},\quad
\|\mathcal A_{\mathbb H}^{1/2}z\|_{\mathfrak m}^2
=\sum_{j=1}^\infty\theta_j\|\mathcal Q_jz\|_{\mathfrak m}^2.
\]
We next prove $D(\mathcal A_{\mathbb H}^{1/2})=\mathbb V$.
For each $F_j$, choose a $\mathfrak m$-orthonormal basis $\{e_{j,\ell}\}_{\ell=1}^{d_j}$, where $d_j:=\dim F_j$.
Then
\[
\mathfrak a(e_{j,\ell},v)=\theta_j\mathfrak m(e_{j,\ell},v),\qquad v\in \mathbb V.
\]
Set $f_{j,\ell}:=\theta_j^{-1/2}e_{j,\ell}$.
Taking $v=f_{k,\ell}$ in the above identity shows that $\{f_{j,\ell}\}_{\ell=1}^{d_j}$ is an orthonormal basis of $(\mathbb V,\mathfrak a(\cdot,\cdot))$, and
\[
\mathfrak a(v,v)=\sum_{j=1}^\infty \sum_{\ell =1}^{d_j}|\mathfrak a(v,f_{j,\ell})|^2
=\sum_{j=1}^\infty \sum_{\ell =1}^{d_j}\theta_j|\mathfrak m(v,e_{j,\ell})|^2
=\sum_{j=1}^\infty \theta_j\|\mathcal Q_j v\|_{\mathfrak m}^2
=\|\mathcal A^{1/2}_{\mathbb H}v\|_{\mathfrak m}^2,\quad
\forall \, v \in \mathbb V.
\]
Thus $\mathbb V\subset D(\mathcal A_{\mathbb H}^{1/2})$.
Conversely, let $z\in D(\mathcal A_{\mathbb H}^{1/2})$ and set $z_J:=\sum_{j=1}^J\mathcal Q_jz$.
Since $F_j\subset D(\mathcal A_{\mathbb H})\subset \mathbb V$, one has $z_J\in \mathbb V$ for every $J\ge1$.
The equivalence $\mathfrak a(z_J-z_I,z_J-z_I)\asymp\|z_J-z_I\|_{\mathbb V}^2$ shows that $\{z_J\}_{J\ge1}$ is a Cauchy sequence in $\mathbb V$, and thus $z_J\to\widetilde z$ in $\mathbb V$ for some $\widetilde z\in \mathbb V$.
By the continuous embedding $\mathbb V\hookrightarrow \mathbb H$, we also have $z_J\to\widetilde z$ in $\mathbb H$; since $z_J\to z$ in $\mathbb H$, we conclude that $z=\widetilde z\in \mathbb V$.

Recall that $E_j=\ker(\mathcal I+\mathcal A_{\mathbb H}-\lambda_j\mathcal I)$ and $\lambda_j=\theta_j+1$. Thus $E_j=F_j$ and $\mathcal P_j=\mathcal Q_j$. Since
\[
\sum_{j=1}^\infty(1+\theta_j)\|\mathcal P_jz\|_{\mathfrak m}^2<\infty
\quad\Longleftrightarrow\quad
\sum_{j=1}^\infty\theta_j\|\mathcal P_jz\|_{\mathfrak m}^2<\infty,
\]
we obtain $D(\mathcal L_{\rm sp}^{1/2})=D(\mathcal A_{\mathbb H}^{1/2})=\mathbb V$ and
\[
\|(\mathcal I+\mathcal A_{\mathbb H})^{1/2}z\|_{\mathfrak m}^2
=\|z\|_{\mathfrak m}^2+\mathfrak a(z,z)
\asymp\mathfrak a(z,z),\qquad z\in \mathbb V.
\]
This proves \eqref{wp:eq:scale-equivalence}.
By Proposition~\ref{prop:Ah_Auh}, $\mathcal A_{\mathbb H}$ is nonnegative and self-adjoint, hence $\mathcal L_{\rm sp}\ge\mathcal I$. The compact embedding $\mathbb V\hookrightarrow \mathbb H$ then implies that $\mathcal L_{\rm sp}^{-1}$ is compact on $\mathbb H$.
Finally, for $z,w\in \mathbb V$, the $\mathfrak m$-orthogonality of $\mathcal P_j$ and $\mathcal A_{\mathbb H}\mathcal P_jz=\theta_j\mathcal P_jz$ give
\[
\mathfrak a_1(\mathcal P_jz,w)
=\theta_j\mathfrak m(\mathcal P_jz,w)
=\theta_j\mathfrak m(z,\mathcal P_jw)
=\mathfrak a_1(z,\mathcal P_jw),
\]
which proves \eqref{wp:eq:block-invariance}.
\end{proof}

\subsection{One-dimensional Timoshenko beam equations}\label{wp:sec:timo}
\paragraph{Hilbert spaces $\mathbb V$ and $\mathbb H$, bilinear forms $\mathfrak m$ and $\mathfrak a_\nu$, and assumptions on the kernels.}
Let $l>0$ be the beam length, and let $\phi(x,t)$ and $\psi(x,t)$ denote the transverse displacement and the rotation angle of the cross section, respectively.
Set $\eta:=\phi_x+\psi$, and let $\rho_1,\rho_2,\kappa,b>0$ be constants.
{
The three Timoshenko beam equations in \cite[Eqs.~(2.12), (2.14)--(2.15)]{Alves2019} are as follows.

\noindent\textup{(i)} The viscoelastic constitutive law acts only on the bending moment:
\begin{equation}\label{wp:eq:timo-bending}
\left\{
\begin{aligned}
 \rho_1\phi_{tt}-\kappa\eta_x&=0,\quad (x,t)\in(0,l)\times(0,T],\\
 \rho_2\psi_{tt}-b\bigl(\psi_{xx}-g_{\rm b}*\psi_{xx}\bigr)+\kappa\eta&=0,\quad (x,t)\in(0,l)\times(0,T].
\end{aligned}\right.
\end{equation}
\noindent\textup{(ii)} The viscoelastic constitutive law acts only on the shear force:
\begin{equation}\label{wp:eq:timo-shear}
\left\{
\begin{aligned}
 \rho_1\phi_{tt}-\kappa\bigl(\eta_x-g_{\rm s}*\eta_x\bigr)&=0,\quad (x,t)\in(0,l)\times(0,T],\\
 \rho_2\psi_{tt}-b\psi_{xx}+\kappa\bigl(\eta-g_{\rm s}*\eta\bigr)&=0,\quad (x,t)\in(0,l)\times(0,T].
\end{aligned}\right.
\end{equation}
\noindent\textup{(iii)} The viscoelastic constitutive law acts on both the bending moment and the shear force:
\begin{equation}\label{eq:alves-215}
\left\{
\begin{aligned}
 \rho_1\phi_{tt}-\kappa\bigl(\eta_x-g_{\rm s}*\eta_x\bigr)&=0,\quad (x,t)\in(0,l)\times(0,T],\\
 \rho_2\psi_{tt}-b\bigl(\psi_{xx}-g_{\rm b}*\psi_{xx}\bigr)
 +\kappa\bigl(\eta-g_{\rm s}*\eta\bigr)&=0,\quad (x,t)\in(0,l)\times(0,T].
\end{aligned}\right.
\end{equation}
}
We impose the boundary and initial conditions \cite[Eqs.~(3.3)--(3.4)]{Alves2019}
\begin{equation}\label{wp:eq:timo-boundary-initial}
\begin{gathered}
 \phi(0,t)=\phi(l,t)=0,\qquad\psi_x(0,t)=\psi_x(l,t)=0,\\
 u(0)=u_0:=(\phi_0,\psi_0),\qquad u_t(0)=u_1:=(\phi_1,\psi_1),\qquad
 \int_0^l\psi_i(x)\,\dd x=0\quad(i=0,1).
\end{gathered}
\end{equation}
{
Equations~\eqref{wp:eq:timo-bending} and~\eqref{wp:eq:timo-shear} correspond to the cases $g_{\rm s}\equiv0$ and $g_{\rm b}\equiv0$ in~\eqref{eq:alves-215}, respectively. Moreover, \cite[Theorem~3.2]{Alves2019} established existence and uniqueness of weak and strong solutions of~\eqref{wp:eq:timo-shear} for smooth nonincreasing kernels.
}

Define
\begin{equation}\label{wp:eq:timo-HV}
\begin{gathered}
 L_*^2(0,l):=\left\{v\in L^2(0,l):\int_0^lv(x)\,\dd x=0\right\},\qquad
 H_*^1(0,l):=H^1(0,l)\cap L_*^2(0,l),\\
 \mathbb H:=L^2(0,l)\times L_*^2(0,l),\qquad
 \mathbb V:=H_0^1(0,l)\times H_*^1(0,l).
\end{gathered}
\end{equation}
The Poincar\'e inequality and density of smooth functions imply that $\mathbb V$ is continuously and densely embedded in $\mathbb H$.
For $u=(\phi,\psi)$ and $w=(\widetilde\phi,\widetilde\psi)$, define the bilinear forms by
\begin{equation}\label{wp:eq:timo-total-form}
\begin{aligned}
 \mathfrak m(u,w)&:=\rho_1(\phi,\widetilde\phi)_{L^2(0,l)}
                       +\rho_2(\psi,\widetilde\psi)_{L^2(0,l)},\qquad u,w\in \mathbb H,\\
 \mathfrak a_{\rm s}(u,w)&:=\kappa(\phi_x+\psi,\widetilde\phi_x+\widetilde\psi)_{L^2(0,l)},\\
 \mathfrak a_{\rm b}(u,w)&:=b(\psi_x,\widetilde\psi_x)_{L^2(0,l)},\qquad u,w\in \mathbb V.
\end{aligned}
\end{equation}
The Poincar\'e and Cauchy--Schwarz inequalities give \eqref{wp:eq:forms-sum}.
{
The three models differ in the convolution terms appearing in~\eqref{wp:eq:timo-bending}, \eqref{wp:eq:timo-shear}, and~\eqref{eq:alves-215}.
}
Their kernels and bilinear forms are listed below.
\begin{center}
\begin{tabular}{@{}llll@{}}
\toprule
Model & Number of kernels & $\mathfrak a_\nu$ & $\mathfrak a_0$\\
\midrule
{\eqref{wp:eq:timo-bending}} & $K=1$ & $\mathfrak a_1=\mathfrak a_{\rm b}$ & $\mathfrak a_{\rm s}$\\
{\eqref{wp:eq:timo-shear}} & $K=1$ & $\mathfrak a_1=\mathfrak a_{\rm s}$ & $\mathfrak a_{\rm b}$\\
{\eqref{eq:alves-215}} & $K=2$ & $\mathfrak a_1=\mathfrak a_{\rm b},\mathfrak a_2=\mathfrak a_{\rm s}$ & $0$\\
\bottomrule
\end{tabular}
\end{center}
The original assumptions require the kernel to be differentiable and nonincreasing, with $g(0)>0$ and $\int_0^\infty g(s)\,\dd s<1$ (see \cite[Assumption~3.1 and Eq.~(3.5)]{Alves2019}).
Write $g_{\rm b}:=g_1$ and $g_{\rm s}:=g_2$.
Here, we allow positive, nonincreasing, integrable kernels with $g_\nu(0+)=+\infty,\ \nu=1,2$.
Set $\gamma_{\rm b}:=\|g_{\rm b}\|_{L^1(0,\infty)}$ and $\gamma_{\rm s}:=\|g_{\rm s}\|_{L^1(0,\infty)}$, and suppose that $\gamma_{\rm b}<1$ and $\gamma_{\rm s}<1$.
Then
\begin{equation}\label{wp:eq:timo-residual}
 \mathfrak a_\infty
 =(1-\gamma_{\rm s})\mathfrak a_{\rm s}
  +(1-\gamma_{\rm b})\mathfrak a_{\rm b},\qquad
 \mathfrak a_\infty(u,u)
 \ge\min\{1-\gamma_{\rm s},1-\gamma_{\rm b}\}\mathfrak a(u,u).
\end{equation}
Thus \eqref{wp:eq:residual-coercivity} holds.

\paragraph{Associated operators and domain compatibility.}
Set $H^2_{N,*}(0,l):=\{v\in H^2(0,l)\cap L_*^2(0,l):v_x(0)=v_x(l)=0\}$.
By \eqref{wp:eq:H-realization} and integration by parts, the operators associated with $\mathfrak a_{\rm s}$ and $\mathfrak a_{\rm b}$ in $\mathbb H$ are
\begin{equation}\label{wp:eq:timo-component-domains}
\begin{aligned}
 D(\mathcal A_{{\rm s},\mathbb H})
 &=\{(\phi,\psi)\in \mathbb V:\phi_x+\psi\in H^1(0,l)\},
 &\mathcal A_{{\rm s},\mathbb H}u
 &=\left(-\frac\kappa{\rho_1}(\phi_x+\psi)_x,
                 \frac\kappa{\rho_2}(\phi_x+\psi)\right),\\
 D(\mathcal A_{{\rm b},\mathbb H})
 &=H_0^1(0,l)\times H^2_{N,*}(0,l),
 &\mathcal A_{{\rm b},\mathbb H}u
 &=\left(0,-\frac b{\rho_2}\psi_{xx}\right).
\end{aligned}
\end{equation}
The operator associated with $\mathfrak a$ is
\begin{equation}\label{wp:eq:timo-total-domain}
\begin{gathered}
 D(\mathcal A_{\mathbb H})
 =(H^2(0,l)\cap H_0^1(0,l))\times H^2_{N,*}(0,l),\\
 \mathcal A_{\mathbb H}u
 =\left(-\frac\kappa{\rho_1}(\phi_x+\psi)_x,
         -\frac b{\rho_2}\psi_{xx}
          +\frac\kappa{\rho_2}(\phi_x+\psi)\right).
\end{gathered}
\end{equation}
Therefore, $D(\mathcal A_{\mathbb H})\subset D(\mathcal A_{{\rm s},\mathbb H})\cap D(\mathcal A_{{\rm b},\mathbb H})$,
and all three models satisfy~\eqref{wp:eq:domain-inclusion}.
\paragraph{Verification of Assumption~\ref{wp:ass:common-scale}.}
Let $L_D:=-\partial_{xx}$ be the Dirichlet Laplacian with domain $D(L_D)=H^2(0,l)\cap H_0^1(0,l)$, and let $L_{N,*}:=-\partial_{xx}$ be the Neumann Laplacian on the mean-zero space, with
$D(L_{N,*})=\{\psi\in H^2(0,l)\cap L_*^2(0,l):\psi'(0)=\psi'(l)=0\}$.
Both $L_D$ and $L_{N,*}$ are positive self-adjoint operators. Their symmetry follows from integration by parts, while the Poincar\'e inequality (see~\cite[Corollaries on pp.~290 and 312]{Brezis2011}) shows that they are nonnegative. Finally,~\cite[Example~1 and Proposition~8.16, p.~222; Example~3 and Proposition~8.17, p.~225]{Brezis2011} implies that both are maximal, and hence positive self-adjoint.
Define
\begin{equation}\label{wp:eq:timo-natural-scale}
 \mathcal L_{\mathrm{sp}}:=\mathcal I+\operatorname{diag}(L_D,L_{N,*}).
\end{equation}
To prove that $\mathcal L_{\mathrm{sp}}^{-1}$ is compact, it suffices to show that $(\mathcal I+L_D)^{-1}$ and $(\mathcal I+L_{N,*})^{-1}$ are compact. The maximality of $L_D$ and $L_{N,*}$ implies that $\mathcal I+L_D$ and $\mathcal I+L_{N,*}$ are surjective. Since their restrictions to ${D(L_D)}$ and ${D(L_{N,*})}$, respectively, are continuous and injective, the bounded inverse theorem~\cite[Corollary~2.7, p.~35]{Brezis2011} yields the bounded inverse operators
\begin{align*}
S_D&:=(\mathcal I+L_D)^{-1}:L^2(0,l)\to D(L_D),\\
S_{N,*}&:=(\mathcal I+L_{N,*})^{-1}:L_*^2(0,l)\to {D(L_{N,*})}.
\end{align*}
Next, consider the natural embeddings
\begin{align*}
i_{1,D}&:H_0^1(0,l)\to H^1(0,l), & i_2&:H^1(0,l)\to C[0,l],\\
i_{1,N}&:H_*^1(0,l)\to H^1(0,l), & i_3&:C[0,l]\to L^2(0,l).
\end{align*}
The embeddings $i_{1,D}$, $i_{1,N}$, and $i_3$ are continuous, whereas $i_2$ is compact by~\cite[Theorem~8.8 and Eq.~(6), pp.~212--213]{Brezis2011}. By the ideal property of compact operators~\cite[Proposition~6.3]{Brezis2011}, 
$(\mathcal I+L_D)^{-1}=i_3\circ i_2\circ i_{1,D}\circ S_D$ and $(\mathcal I+L_{N,*})^{-1}=i_3\circ i_2\circ i_{1,N}\circ S_{N,*}$
imply that both $(\mathcal I+L_D)^{-1}$ and $(\mathcal I+L_{N,*})^{-1}$ are compact.

To determine the eigenvalues $\lambda_j$ and eigenspaces $E_j=\ker(\mathcal L_{\mathrm{sp}}-\lambda_j\mathcal I)$, let $u=(\phi,\psi)\in D(\mathcal L_{\mathrm{sp}})$ satisfy $(\mathcal L_{\mathrm{sp}}-\lambda_j\mathcal I)u=0$. By~\eqref{wp:eq:timo-natural-scale}, this is equivalent to
\[
\begin{pmatrix}
(\mathcal I+L_D-\lambda_j\mathcal I)\phi\\
(\mathcal I+L_{N,*}-\lambda_j\mathcal I)\psi
\end{pmatrix}=\begin{pmatrix}0\\0\end{pmatrix}
\quad\Longleftrightarrow\quad
\begin{cases}
(\mathcal I+L_D-\lambda_j\mathcal I)\phi=0,&\phi\in D(L_D),\\
(\mathcal I+L_{N,*}-\lambda_j\mathcal I)\psi=0,&\psi\in D(L_{N,*}).
\end{cases}
\]
Solving these second-order equations gives $\phi(x)=\alpha\sin(c_jx)$ and $\psi(x)=\beta\cos(c_jx)$, where $c_j:=j\pi/l$.
Set $w_j(x):=\sqrt{2/l}\sin(c_jx)$ and $v_j(x):=\sqrt{2/l}\cos(c_jx)$.
Then
\begin{equation}\label{wp:eq:timo-blocks}
 E_j:=\operatorname{span}\{(w_j,0),(0,v_j)\},\qquad
 \lambda_j=1+c_j^2,\qquad j\ge1.
\end{equation}

We next verify \eqref{wp:eq:scale-equivalence}.
Parseval's identity and integration by parts give $H_0^1(0,l)\subset D(L_D^{1/2})$.
The definition of weak derivatives and Sobolev embedding \cite[Theorem~8.2, p.~204]{Brezis2011} give the reverse inclusion.
The same argument for $L_{N,*}$ yields
$D(L_D^{1/2})=H_0^1(0,l)$ and $D(L_{N,*}^{1/2})=H_*^1(0,l)$.
Hence $\mathbb V=D(\mathcal L_{\mathrm{sp}}^{1/2})$.
Parseval's identity and the Poincar\'e inequality imply
$\|\mathcal L_{\mathrm{sp}}^{1/2}v\|_{\mathfrak m}^2\asymp\|v\|_{\mathbb V}^2\asymp\mathfrak a(v,v)$,
which proves \eqref{wp:eq:scale-equivalence}.

It remains to verify~\eqref{wp:eq:block-invariance}. Let $u,\widetilde u\in \mathbb V$ and expand $u=\sum_{k=1}^\infty\mathcal P_ku$ and $\widetilde u=\sum_{k=1}^\infty\mathcal P_k\widetilde u$ in $\mathfrak a_\nu(u,\mathcal P_j\widetilde u)$ and $\mathfrak a_\nu(\mathcal P_ju,\widetilde u)$. It is therefore enough to verify that
\[
\mathfrak a_\nu(z_j,z_k)=0,\qquad j\ne k,\quad z_j\in E_j,\quad z_k\in E_k.
\]
For $z_j=(\alpha_jw_j,\beta_jv_j)$ and $z_k=(\alpha_kw_k,\beta_kv_k)$, direct calculation using \eqref{wp:eq:timo-total-form} gives
$\mathfrak a_{\rm b}(z_j,z_k)=\mathfrak a_{\rm s}(z_j,z_k)=0$.

{
Combining the preceding verification with Theorem~\ref{wp:thm:weighted-high}, we obtain the high-order regularity results for the three Timoshenko beam equations.
\begin{theorem}[High-order regularity of viscoelastic Timoshenko beam equations]\label{wp:thm:timo-regularity}
Consider the equation~\eqref{wp:eq:timo-bending}, \eqref{wp:eq:timo-shear}, or~\eqref{eq:alves-215}, with the initial and boundary conditions~\eqref{wp:eq:timo-boundary-initial}.
For $r\ge0$, take
\[
 \HH_r=D((\mathcal I+L_D)^{r/2})\times D((\mathcal I+L_{N,*})^{r/2}),
\]
with the norm given by~\eqref{wp:eq:scale-spaces}.
Let $q\ge1$ be an integer and suppose $(u_0,u_1)\in\HH_q\times\HH_{q-1}$, where $u_i=(\phi_i,\psi_i)$ ($i=0,1$). Set $\mathcal D_q=\|u_0\|_{\HH_q}+\|u_1\|_{\HH_{q-1}}$.

\textup{(i)} The equation has a unique weak solution $u=(\phi,\psi)$, whose original energy~\eqref{wp:eq:original-energy} is nonincreasing, and
\[
 u\in C([0,T];\HH_q)\cap C^1([0,T];\HH_{q-1}),\qquad
 \sup_{0\le t\le T}(\|u(t)\|_{\HH_q}+\|u'(t)\|_{\HH_{q-1}})\le C\mathcal D_q.
\]
If $q\ge2$, then $u$ is also the unique strong solution.

\textup{(ii)} If, in addition, $q\ge2$ and there exist $m\in\N_0$ and $\alpha<1$ such that the memory kernels satisfy~\eqref{wp:eq:kernel-weighted-derivatives}, then, with $r_*=\min\{q,m+3\}$,
\begin{equation}\label{wp:eq:timo-high-result}
\begin{gathered}
 u^{(j)}\in\begin{cases}
 C([0,T];\HH_{q-j}),&j=0,1,2,\\
 C((0,T];\HH_{q-j}),&3\le j\le r_*,
 \end{cases}\\
 \|u^{(j)}(t)\|_{\HH_{q-j}}\le C\mathcal D_q\chi_{\alpha+j-3}(t),
 \qquad 0<t\le T,\quad 0\le j\le r_*.
\end{gathered}
\end{equation}
Here $C$ is independent of $t$ and the initial data.
\end{theorem}
}

\subsection{A two-dimensional viscoelastic plate equation}\label{wp:sec:plate}
\paragraph{Hilbert spaces $\mathbb V$ and $\mathbb H$, bilinear forms $\mathfrak m$ and $\mathfrak a_\nu$, and assumptions on the kernel.}
Let $0<\sigma<1/2$.
The viscoelastic plate equation studied in \cite[Eq.~(1.1)]{MessaoudiMukiawa2016} on the rectangle $\Omega:=(0,\pi)\times(-\ell,\ell)$, $\ell>0$, is
\begin{equation}\label{wp:eq:plate-equation}
\begin{gathered}
 u_{tt}+\Delta^2u-\int_0^t g(t-s)\Delta^2u(s)\,\dd s=0,
 \qquad(x,y,t)\in\Omega\times(0,T],\\
 u(0)=u_0,\qquad u_t(0)=u_1.
\end{gathered}
\end{equation}
The boundary conditions are
\begin{equation}\label{wp:eq:plate-boundary}
\begin{aligned}
 u=u_{xx}=0,&\qquad(x,y)\in\{0,\pi\}\times(-\ell,\ell),\\
 u_{yy}+\sigma u_{xx}=0,\quad
 u_{yyy}+(2-\sigma)u_{xxy}=0,&\qquad(x,y)\in(0,\pi)\times\{-\ell,\ell\}.
\end{aligned}
\end{equation}
Set $\mathbb H:=L^2(\Omega)$ and $\mathbb V:=\{z\in H^2(\Omega):z=0\text{ on }\{0,\pi\}\times(-\ell,\ell)\}$.
The compact embedding $H^2(\Omega)\hookrightarrow \mathbb H$ and the inclusion $C_c^\infty(\Omega)\subset \mathbb V$ imply that $\mathbb V$ is compactly and densely embedded in $\mathbb H$.
Since there is only one kernel, take $K=1$ and $\mathfrak a_0=0$.
Define
\begin{equation}\label{wp:eq:plate-spaces-form}
\begin{gathered}
 \mathfrak m(z,w):=(z,w)_{L^2(\Omega)},\qquad z,w\in \mathbb H,\\
 \mathfrak a_1(z,w):=
 \int_\Omega\left[\Delta z\,\Delta w
 +(1-\sigma)\bigl(2z_{xy}w_{xy}-z_{xx}w_{yy}-z_{yy}w_{xx}\bigr)\right]\,\dd x\dd y,
 \quad z,w\in \mathbb V.
\end{gathered}
\end{equation}
Condition~\eqref{wp:eq:forms-sum} follows from \cite[Lemma~4.1]{FerreroGazzola2015}.
The kernel assumptions in \cite[Assumptions~(A1)--(A2) and Eqs.~(2.1)--(2.2)]{MessaoudiMukiawa2016} require $g$ to be positive and differentiable, with $g(0)>0$, $\ell_0:=1-\int_0^\infty g(s)\,\dd s>0$, and $g'(t)\le-\xi(t)g(t)$ for some function $\xi>0$.
Thus $g$ is nonincreasing and belongs to $L^1(0,\infty)$, and
$\mathfrak a_\infty=(1-\|g\|_{L^1(0,\infty)})\mathfrak a=\ell_0\mathfrak a$.
Hence \eqref{wp:eq:residual-coercivity} holds.

\paragraph{Associated operators and domain compatibility.}
Since $\mathfrak a_1=\mathfrak a$, one has $\mathcal A_{1,\mathbb H}=\mathcal A_{\mathbb H}$ and $D(\mathcal A_{1,\mathbb H})=D(\mathcal A_{\mathbb H})$.
By~\eqref{wp:eq:H-realization} and integration by parts, $\mathcal A_{\mathbb H}=\Delta^2$ with domain
\begin{equation}
D(\mathcal A_{\mathbb H})=
\left\{z\in H^4(\Omega)\cap \mathbb V:
 \begin{array}{ll}
 z_{xx}=0,&x=0,\pi,\\
 z_{yy}+\sigma z_{xx}=0,\quad
 z_{yyy}+(2-\sigma)z_{xxy}=0,&y=\pm\ell
 \end{array}\right\}.
\label{eq:plate-classical-domain-bc}
\end{equation}

\paragraph{Verification of Assumption~\ref{wp:ass:common-scale}.}
Taking $\mathcal L_{\mathrm{sp}}:=\mathcal I+\mathcal A_{\mathbb H}$, it follows from Lemma~\ref{lem:proportional} that Assumption~\ref{wp:ass:common-scale} is satisfied. To determine $E_j$ and $\lambda_j$, fix $m\in\mathbb N$ and seek eigenfunctions of the form $e_m(x,y):=\sin(mx)Y(y)$. Substituting this expression into $\Delta^2e_m=\mu e_m$ with $e_m\in D(\mathcal A_{\mathbb H})$ shows that $Y$ satisfies
\begin{equation}\label{eq:plate-y-eigenproblem}
\left\{\begin{aligned}
 Y^{(4)}(y)-2m^2Y''(y)+(m^4-\mu)Y(y)&=0,&&-\ell<y<\ell,\\
 Y''(\pm\ell)-\sigma m^2Y(\pm\ell)&=0,\\
 Y^{(3)}(\pm\ell)-(2-\sigma)m^2Y'(\pm\ell)&=0.
\end{aligned}\right.
\end{equation}
For each $m\ge1$, arrange the eigenvalues of~\eqref{eq:plate-y-eigenproblem} in nondecreasing order, repeated according to geometric multiplicity, as $\{\mu_{m,n}\}_{n\ge1}$. For example, if the distinct eigenvalues for a given $m$ are $2$, $5$, and $9$, where the eigenspace associated with $5$ is two-dimensional, then $\mu_{m,1}=2$, $\mu_{m,2}=\mu_{m,3}=5$, and $\mu_{m,4}=9$. Let $Y_{m,n}$ denote an eigenfunction corresponding to $\mu_{m,n}$ (see~\cite[Theorem~7.6]{FerreroGazzola2015} for explicit formulas for $Y_{m,n}$ and $\mu_{m,n}$), and define $e_{m,n}(x,y):=Y_{m,n}(y)\sin(mx)$. By~\cite[Theorem~3.4]{FerreroGazzola2015}, $\{e_{m,n}\}_{m,n\in\mathbb N}$ is a complete orthogonal system in $\mathbb V$; because $\mathbb V\hookrightarrow \mathbb H$ is dense and continuous and the functions $e_{m,n}$ are orthogonal in $\mathbb H$, it is also a complete orthogonal system in $\mathbb H$. Arranging the distinct values among $\{\mu_{m,n}\}_{m,n\in\mathbb N}$ in increasing order as $\{\mu_j\}_{j\ge1}$, we conclude that $E_j=\operatorname{span}\{e_{m,n}:\mu_{m,n}=\mu_j\}$ and $\lambda_j=1+\mu_j$ for all $j\ge1$.

{
Combining the preceding verification with Theorem~\ref{wp:thm:weighted-high} yields the following theorem.
\begin{theorem}[High-order regularity of the viscoelastic plate equation]\label{wp:thm:plate-regularity}
Consider the equation~\eqref{wp:eq:plate-equation} with boundary conditions~\eqref{wp:eq:plate-boundary} and $0<\sigma<1/2$.
For $r\ge0$, take
\[
 \HH_r=D((\mathcal I+\mathcal A_{\mathbb H})^{r/2}),\qquad
 \|z\|_{\HH_r}=\|(\mathcal I+\mathcal A_{\mathbb H})^{r/2}z\|_{L^2(\Omega)}.
\]
Let $q\ge1$ be an integer and suppose $(u_0,u_1)\in\HH_q\times\HH_{q-1}$. Set $\mathcal D_q=\|u_0\|_{\HH_q}+\|u_1\|_{\HH_{q-1}}$.

\textup{(i)} The equation has a unique weak solution $u$, whose original energy~\eqref{wp:eq:original-energy} is nonincreasing, and
\[
 u\in C([0,T];\HH_q)\cap C^1([0,T];\HH_{q-1}),\qquad
 \sup_{0\le t\le T}(\|u(t)\|_{\HH_q}+\|u'(t)\|_{\HH_{q-1}})\le C\mathcal D_q.
\]
If $q\ge2$, then $u$ is also the unique strong solution.

\textup{(ii)} If, in addition, $q\ge2$ and there exist $m\in\N_0$ and $\alpha<1$ such that $g$ satisfies~\eqref{wp:eq:kernel-weighted-derivatives}, then, with $r_*=\min\{q,m+3\}$,
\begin{equation}\label{wp:eq:plate-high-result}
\begin{gathered}
 u^{(j)}\in\begin{cases}
 C([0,T];\HH_{q-j}),&j=0,1,2,\\
 C((0,T];\HH_{q-j}),&3\le j\le r_*,
 \end{cases}\\
 \|u^{(j)}(t)\|_{\HH_{q-j}}\le C\mathcal D_q\chi_{\alpha+j-3}(t),
 \qquad 0<t\le T,\quad 0\le j\le r_*.
\end{gathered}
\end{equation}
Here $C$ is independent of $t$ and the initial data.
\end{theorem}
}

\subsection{A three-dimensional Cole--Cole Maxwell equation}
\label{em:sec:cole-cole}
\paragraph{Hilbert spaces $\mathbb V$ and $\mathbb H$, bilinear forms $\mathfrak m$ and $\mathfrak a_\nu$.}
Let $\Omega\subset\mathbb R^3$ be a bounded, simply connected Lipschitz domain with connected boundary $\partial\Omega$, and let $\boldsymbol n$ denote the outward unit normal to $\partial\Omega$. This class of domains extends the geometric setting of bounded convex Lipschitz polyhedral domains with connected boundary considered in~\cite[p.~3154]{LiHuangLin2011}.

Consider a homogeneous, isotropic medium with material constants $\varepsilon_0,\mu_0,\tau_0>0$, $\varepsilon_s>\varepsilon_\infty>0$, and Cole--Cole exponent $0<\beta<1$. Let $\boldsymbol P$ and $\boldsymbol E$ denote the polarization and electric fields, respectively, and define the electric displacement by $\boldsymbol D:=\varepsilon_0\varepsilon_\infty\boldsymbol E+\boldsymbol P$. The Maxwell equations, constitutive relation, and boundary conditions are given in~\cite[Eqs.~(2.3), (2.6)--(2.9)]{LiHuangLin2011}. Denoting by $\boldsymbol E_0$ and $\boldsymbol H_0$ the initial electric and magnetic fields, we impose a perfectly conducting boundary condition, zero initial polarization, and divergence-free initial data:
\begin{equation}\label{em:eq:physical-initial}
 \boldsymbol n\times\boldsymbol E=0\quad\text{on }\partial\Omega,\qquad
 \boldsymbol P(0)=0,\qquad
 \nabla\cdot\boldsymbol E_0=\nabla\cdot\boldsymbol H_0=0\quad\text{in }\Omega.
\end{equation}
Under these conditions, \cite[Lemma~2.2 and Eq.~(2.20)]{LiHuangLin2011} give $\nabla\cdot\boldsymbol D=0$.
Set
\begin{equation}\label{em:eq:kernel-definition}
\begin{gathered}
 a_{\rm em}:=\frac1{\mu_0\varepsilon_0\varepsilon_\infty},\quad
 b_{\rm em}:=\frac{\varepsilon_s-\varepsilon_\infty}
 {\mu_0\varepsilon_0\varepsilon_\infty^2\tau_0^\beta},\quad
 \lambda_{\rm em}:=\frac{\varepsilon_s}{\varepsilon_\infty\tau_0^\beta},\\
 E_{\beta,\gamma}(z):=\sum_{k=0}^{\infty}\frac{z^k}{\Gamma(\beta k+\gamma)},\quad
 h_{\beta,\lambda}(t):=t^{\beta-1}E_{\beta,\beta}(-\lambda t^\beta),\quad
 g(t):=\frac{b_{\rm em}}{a_{\rm em}}h_{\beta,\lambda_{\rm em}}(t).
\end{gathered}
\end{equation}
Here, $E_{\beta,\gamma}$ is the two-parameter Mittag--Leffler function, and $\gamma,\lambda>0$.
Let $\boldsymbol D_0:=\varepsilon_0\varepsilon_\infty\boldsymbol E_0$ and $\boldsymbol D_1:=\nabla\times\boldsymbol H_0$.
By~\cite[Lemma~2.1]{HuangWang2019}, the electric displacement $\boldsymbol D$ satisfies
\begin{equation}\label{em:eq:pvide}
\left\{\begin{alignedat}{2}
 &\boldsymbol D_{tt}+a_{\rm em}\nabla\times(\nabla\times\boldsymbol D)
 -a_{\rm em}g*(\nabla\times(\nabla\times\boldsymbol D))=0,
 &\quad&\text{in }\Omega\times(0,T],\\
 &\boldsymbol n\times\boldsymbol D=0,&&\text{on }\partial\Omega\times(0,T],\\
 &\nabla\cdot\boldsymbol D=0,&&\text{in }\Omega\times[0,T],\\
 &\boldsymbol D(0)=\boldsymbol D_0,\qquad\boldsymbol D_t(0)=\boldsymbol D_1,
 &&\text{in }\Omega.
\end{alignedat}\right.
\end{equation}
The curl $\nabla\times$ and divergence $\nabla\cdot$ are understood in the distributional sense.
Define
\[
\begin{aligned}
 H(\curl;\Omega)&:=
 \{\boldsymbol z\in L^2(\Omega)^3:\nabla\times\boldsymbol z\in L^2(\Omega)^3\},\ H(\Div;\Omega):=\{\boldsymbol z\in L^2(\Omega)^3:
\nabla\cdot \boldsymbol z\in L^2(\Omega)\},\\
 H_0(\curl;\Omega)&:=
 \overline{C_c^\infty(\Omega)^3}^{\,H(\curl;\Omega)}
 =\{\boldsymbol z\in H(\curl;\Omega):
 \boldsymbol n\times\boldsymbol z=0\ \text{on }\partial\Omega\}.
\end{aligned}
\]
Take $u:=\boldsymbol D$ in \eqref{eq:abstract-pvide-operator} and set
\begin{equation}\label{em:eq:spaces}
\begin{aligned}
 \mathbb H&:=\{\boldsymbol z\in L^2(\Omega)^3:\nabla\cdot\boldsymbol z=0\},\qquad
 \mathbb V:=H_0(\curl;\Omega)\cap \mathbb H,\\
 \|\boldsymbol z\|_{\mathbb H}^2&:=\|\boldsymbol z\|_{L^2(\Omega)}^2,\qquad
 \|\boldsymbol z\|_{\mathbb V}^2:=\|\boldsymbol z\|_{L^2(\Omega)}^2
 +\|\nabla\times\boldsymbol z\|_{L^2(\Omega)}^2.
\end{aligned}
\end{equation}
We next verify that $\mathbb V$ is compactly and densely embedded in $\mathbb H$. First, we show that $\mathbb H$ and $\mathbb V$ are Hilbert spaces. Since $\nabla\cdot$ is closed on $L^2(\Omega)^3$, $\mathbb H$ is a closed subspace of $L^2(\Omega)^3$ and thus a Hilbert space under $\|\cdot\|_{\mathbb H}$. Likewise, since $\nabla\times$ is closed on $L^2(\Omega)^3$, the space $H(\curl;\Omega)$ equipped with $\|\cdot\|_{\mathbb V}$ is a Hilbert space. Both $H_0(\curl;\Omega)$ (by definition) and $\mathbb H\cap H(\curl;\Omega)$ (by the closedness of $\nabla\cdot$) are closed subspaces of $(H(\curl;\Omega),\|\cdot\|_{\mathbb V})$, hence their intersection $\mathbb V=H_0(\curl;\Omega)\cap \mathbb H\cap H(\curl;\Omega)$ is a Hilbert space.

We now show that $\mathbb V$ is compactly embedded in $\mathbb H$. Following the notation of~\cite[p.~71, Eqs.~(3.65)--(3.66)]{Monk2003}, define
\[
 X_N:=H_0(\curl;\Omega)\cap H(\Div;\Omega),\qquad
 X_{N,0}:=\{\boldsymbol z\in X_N:\Div\boldsymbol z=0\}.
\]
Then $\mathbb V=X_{N,0}\subset X_N$, and the graph norm of $X_N$ agrees with $\|\cdot\|_{\mathbb V}$ on $\mathbb V$.
By \cite[Corollary~3.49, p.~71]{Monk2003}, $X_N$ is compactly embedded in $L^2(\Omega)^3$.
Consequently, any bounded sequence in $\mathbb V$ has a strongly convergent subsequence in $L^2(\Omega)^3$ with limit in $\mathbb H$, proving the compactness of $\mathbb V\hookrightarrow \mathbb H$.

To prove that $\mathbb V$ is dense in $\mathbb H$, fix $\boldsymbol z\in \mathbb H$ and choose $\boldsymbol f_n\in C_c^\infty(\Omega)^3$ such that $\boldsymbol f_n\to\boldsymbol z$ in $L^2(\Omega)^3$.
By the Lax--Milgram theorem, there exists a unique $\phi_n\in H_0^1(\Omega)$ satisfying
\begin{equation}\label{eq:fn_phin}
(\nabla\phi_n,\nabla\psi)_{L^2(\Omega)}
=(\boldsymbol f_n,\nabla\psi)_{L^2(\Omega)},\qquad\psi\in H_0^1(\Omega).
\end{equation}
Since $\nabla\cdot\boldsymbol z=0$, we have
$(\boldsymbol z,\nabla\psi)_{L^2(\Omega)}=-(\nabla\cdot\boldsymbol z,\psi)_{L^2(\Omega)}=0$.
Taking $\psi=\phi_n$ therefore gives
$\|\nabla\phi_n\|_{L^2(\Omega)}\le\|\boldsymbol f_n-\boldsymbol z\|_{L^2(\Omega)}\to0$.
Set $\boldsymbol z_n:=\boldsymbol f_n-\nabla\phi_n$.
\eqref{eq:fn_phin} implies $\nabla \cdot \boldsymbol z_n=0$.
Moreover, since $\nabla H_0^1(\Omega):=\{\nabla\phi:\phi\in H_0^1(\Omega)\}\subset H_0(\curl;\Omega)$ (as $C_c^\infty(\Omega)$ is dense in $H_0^1(\Omega)$ and $\nabla\times(\nabla\psi)=0$), and since $\boldsymbol f_n\in C_c^\infty(\Omega)^3\subset H_0(\curl;\Omega)$, we obtain $\boldsymbol z_n\in \mathbb V$ together with
\[
\|\boldsymbol z_n-\boldsymbol z\|_{\mathbb H}
\le \|\boldsymbol f_n-\boldsymbol z\|_{L^2(\Omega)}+\|\nabla\phi_n\|_{L^2(\Omega)}
\longrightarrow 0 \qquad \text{as } n\to\infty.
\]
Thus, $\mathbb V$ is dense in $\mathbb H$.

Since \eqref{em:eq:pvide} contains a single kernel, take $K=1$ and $\mathfrak a_0:=0$, and define
\begin{equation}\label{em:eq:forms}
\begin{aligned}
 \mathfrak m(\boldsymbol z,\boldsymbol w)&:=(\boldsymbol z,\boldsymbol w)_{L^2(\Omega)},
 &&\boldsymbol z,\boldsymbol w\in \mathbb H,\\
 \mathfrak a_1(\boldsymbol z,\boldsymbol w)&:=a_{\rm em}
 (\nabla\times\boldsymbol z,\nabla\times\boldsymbol w)_{L^2(\Omega)},
 &&\boldsymbol z,\boldsymbol w\in \mathbb V.
\end{aligned}
\end{equation}
By the Maxwell inequality (see~\cite[Corollary~3.51, p.~72]{Monk2003}), there exists $C_M>0$ such that
\begin{equation}\label{em:eq:maxwell-estimate}
 \|\boldsymbol z\|_{L^2(\Omega)}\le C_M\|\nabla\times\boldsymbol z\|_{L^2(\Omega)},\qquad\boldsymbol z\in \mathbb V.
\end{equation}
Consequently, $\mathfrak a(\boldsymbol z,\boldsymbol z)\asymp\|\boldsymbol z\|_{\mathbb V}^2$.

\paragraph{Complete monotonicity of the kernel and coercivity of $\mathfrak a_\infty$.}
For $0<\beta<1$ and $\lambda>0$, the Mittag--Leffler kernel has the integral representation \cite[Chapter~4, Exercise~4.11.16, p.~111]{GorenfloKilbasMainardiRogosin2020}
\begin{equation}\label{em:eq:positive-density}
\begin{aligned}
h_{\beta,\lambda}(t)&=\int_0^\infty\e^{-rt}\rho_{\beta,\lambda}(r)\,\dd r,\\
\rho_{\beta,\lambda}(r)&:=\frac{\sin(\pi\beta)}{\pi}
\frac{r^\beta}{r^{2\beta}+2\lambda r^\beta\cos(\pi\beta)+\lambda^2}>0.
\end{aligned}
\end{equation}
For any $t_0>0$ and integer $j\in\mathbb N_0$, if $t\in[t_0/2,3t_0/2]$, then $0\le r^j\e^{-rt}\rho_{\beta,\lambda}(r)\le r^j\e^{-rt_0/2}\rho_{\beta,\lambda}(r)\in L^1(0,\infty)$. Thus, by the dominated convergence theorem, we may differentiate~\eqref{em:eq:positive-density} under the integral sign to obtain
\[
(-1)^jh_{\beta,\lambda}^{(j)}(t)
=\int_0^\infty r^j\e^{-rt}\rho_{\beta,\lambda}(r)\,\dd r>0,
\qquad j\ge0,\quad t>0.
\]
Thus $h_{\beta,\lambda}$ is completely monotone.
Since $g=(b_{\rm em}/a_{\rm em})h_{\beta,\lambda_{\rm em}}$ and $b_{\rm em}/a_{\rm em}>0$, the kernel $g$ is also completely monotone and, in particular, strictly positive and nonincreasing.
Since $\rho_{\beta,\lambda}\ge0$, Tonelli's theorem and the change of variables $y=r^\beta$ yield
\[
\int_0^\infty h_{\beta,\lambda}(t)\,\dd t
=\frac{\sin(\pi\beta)}{\pi\beta}
\int_0^\infty\frac{\dd y}{y^2+2\lambda y\cos(\pi\beta)+\lambda^2}
=\frac1\lambda.
\]
Consequently,
\begin{equation}\label{em:eq:kernel-mass}
 \|g\|_{L^1(0,\infty)}
 =\frac{b_{\rm em}}{a_{\rm em}\lambda_{\rm em}}
 =\frac{\varepsilon_s-\varepsilon_\infty}{\varepsilon_s}<1.
\end{equation}
Since $\rho_{\beta,\lambda}(s)\le C_{\beta,\lambda}s^{-\beta}$ for $s>0$, for every $j\in\N_0$ one has
\begin{equation}\label{em:eq:kernel-derivatives}
|g^{(j)}(t)|\le C_j\int_0^\infty s^{j-\beta}\e^{-st}\,\dd s
\le C_jt^{\beta-1-j},\qquad t>0.
\end{equation}
Taking $\alpha:=1-\beta\in(0,1)$ proves \eqref{wp:eq:kernel-weighted-derivatives}.
Finally, substituting~\eqref{em:eq:kernel-mass} into the definition of $\mathfrak a_\infty$ in~\eqref{wp:eq:residual-coercivity},
and using~\eqref{em:eq:maxwell-estimate}, we obtain the coercivity of $\mathfrak a_\infty$:
\begin{equation}\label{em:eq:residual}
 \mathfrak a_\infty(\boldsymbol z,\boldsymbol z)
 =\frac{\|\nabla\times\boldsymbol z\|_{L^2(\Omega)}^2}{\mu_0\varepsilon_0\varepsilon_s}
 \ge\frac{\|\boldsymbol z\|_{\mathbb V}^2}{\mu_0\varepsilon_0\varepsilon_s(1+C_M^2)},\qquad\boldsymbol z\in \mathbb V.
\end{equation}

\paragraph{Associated operators and domain compatibility.}
Since $\mathfrak a_1=\mathfrak a$, we have $\mathcal A_{1,\mathbb H}=\mathcal A_{\mathbb H}$ and $D(\mathcal A_{1,\mathbb H})=D(\mathcal A_{\mathbb H})$.
We now prove that
\begin{equation}\label{em:eq:operator-domains}
\begin{aligned}
D(\mathcal A_{\mathbb H})
 =\{\boldsymbol z\in \mathbb V:
 \nabla\times(\nabla\times\boldsymbol z)\in L^2(\Omega)^3\},\quad
\mathcal A_{\mathbb H}\boldsymbol z
 =a_{\rm em}\nabla\times(\nabla\times\boldsymbol z).
\end{aligned}
\end{equation}
First, let $\boldsymbol z\in D(\mathcal A_{\mathbb H})$ and $\boldsymbol f:=\mathcal A_{\mathbb H}\boldsymbol z\in \mathbb H$.
For any $\boldsymbol\varphi\in C_c^\infty(\Omega)^3$, the Lax--Milgram theorem gives a unique $\psi\in H_0^1(\Omega)$ such that
$(\nabla\psi,\nabla\eta)_{L^2(\Omega)}=(\boldsymbol\varphi,\nabla\eta)_{L^2(\Omega)}$ for every $\eta\in H_0^1(\Omega)$.
Then $\boldsymbol w:=\boldsymbol\varphi-\nabla\psi\in \mathbb V$ and $\nabla\times\boldsymbol w=\nabla\times\boldsymbol\varphi$.
Using the definition of $\mathcal A_{\mathbb H}$ and $\nabla\cdot\boldsymbol f=0$, we obtain
\[
\begin{aligned}
a_{\rm em}(\nabla\times\boldsymbol z,\nabla\times\boldsymbol\varphi)_{L^2(\Omega)}
&=\mathfrak a(\boldsymbol z,\boldsymbol w)
=(\boldsymbol f,\boldsymbol w)_{L^2(\Omega)}
=(\boldsymbol f,\boldsymbol\varphi)_{L^2(\Omega)}.
\end{aligned}
\]
Thus $a_{\rm em}\nabla\times\nabla\times\boldsymbol z=\boldsymbol f=\mathcal A_{\mathbb H}\boldsymbol z$, which proves $\mathcal A_{\mathbb H}=a_{\rm em}\nabla\times\nabla\times$.

Conversely, let $\boldsymbol z\in \mathbb V$ with $\nabla\times\nabla\times\boldsymbol z\in L^2(\Omega)^3$.
For $\boldsymbol w\in \mathbb V\subset H_0(\curl;\Omega)$, choose $\boldsymbol w_n\in C_c^\infty(\Omega)^3$ converging to $\boldsymbol w$ in $H(\curl;\Omega)$.
Then
\[
\begin{aligned}
(\nabla\times\nabla\times\boldsymbol z,\boldsymbol w)_{L^2(\Omega)}
&=\lim_{n\to\infty}(\nabla\times\nabla\times\boldsymbol z,\boldsymbol w_n)_{L^2(\Omega)}\\
&=\lim_{n\to\infty}(\nabla\times\boldsymbol z,\nabla\times\boldsymbol w_n)_{L^2(\Omega)}\\
&=(\nabla\times\boldsymbol z,\nabla\times\boldsymbol w)_{L^2(\Omega)}.
\end{aligned}
\]
Hence
\[
\mathfrak a(\boldsymbol z,\boldsymbol w)
=a_{\rm em}(\nabla\times\boldsymbol z,\nabla\times\boldsymbol w)_{L^2(\Omega)}
=a_{\rm em}(\nabla\times\nabla\times\boldsymbol z,\boldsymbol w)_{L^2(\Omega)},\qquad\boldsymbol w\in \mathbb V.
\]
Thus $\boldsymbol z\in D(\mathcal A_{\mathbb H})$, and~\eqref{em:eq:operator-domains} follows.

\paragraph{Verification of Assumption~\ref{wp:ass:common-scale}.}
Set $\mathcal L_{\mathrm{sp}}:=\mathcal I+\mathcal A_{\mathbb H}$. Lemma~\ref{lem:proportional} guarantees Assumption~\ref{wp:ass:common-scale}.
To compute $E_j$ and $\lambda_j$, consider the eigenvalue problem for $\nabla\times\nabla\times$:
\[
\nabla\times\nabla\times\boldsymbol\varphi=\kappa\boldsymbol\varphi,
\qquad\boldsymbol\varphi\in D(\mathcal A_{\mathbb H})\setminus\{\boldsymbol0\}.
\]
Since $\boldsymbol\varphi\in D(\mathcal A_{\mathbb H})\subset \mathbb V\subset \mathbb H$, we have $\nabla\cdot\boldsymbol\varphi=0$.
The identity
$\nabla\times\nabla\times\boldsymbol\varphi=\nabla(\nabla\cdot\boldsymbol\varphi)-\Delta\boldsymbol\varphi$
therefore gives $\nabla\times\nabla\times\boldsymbol\varphi=-\Delta\boldsymbol\varphi$.
Thus the eigenvalue problem is equivalent to
\begin{equation}\label{em:eq:weak-eigenproblem}
\begin{cases}
-\Delta\boldsymbol\varphi=\kappa\boldsymbol\varphi,\qquad
\nabla\cdot\boldsymbol\varphi=0,&\text{in }\Omega,\\[2mm]
\boldsymbol n\times\boldsymbol\varphi=\boldsymbol0,&\text{on }\partial\Omega,\\[2mm]
\boldsymbol\varphi\in H(\operatorname{curl};\Omega)\cap H(\operatorname{div};\Omega),
\quad\boldsymbol\varphi\ne\boldsymbol0.
\end{cases}
\end{equation}
Let $\{\kappa_j\}_{j\ge1}$ be its distinct eigenvalues, arranged in increasing order.
Equation~\eqref{em:eq:operator-domains} gives
\begin{equation}\label{em:eq:spectral-blocks}
 E_j=\ker(\mathcal A_{\mathbb H}-a_{\rm em}\kappa_j\mathcal I),\qquad
 \lambda_j=1+a_{\rm em}\kappa_j.
\end{equation}

On the rectangular box $\Omega:=(0,L_1)\times(0,L_2)\times(0,L_3)$, where $L_i>0$, the eigenvalue problem~\eqref{em:eq:weak-eigenproblem} can be solved explicitly.
Let $\boldsymbol\varphi=(\varphi_1,\varphi_2,\varphi_3)^\top$ be sufficiently smooth.
On the faces $x_i=0,L_i$,
the boundary condition $\boldsymbol n\times\boldsymbol\varphi=\boldsymbol0$ forces $\varphi_j=0$ for $j\ne i$, which, combined with the divergence-free condition $\nabla\cdot\boldsymbol\varphi=0$, yields $\partial_{x_i}\varphi_i=0$. Consequently, each component $\varphi_i$ ($i=1,2,3$) satisfies
\[
\begin{cases}
-\Delta\varphi_i=\kappa\varphi_i,\\
\partial_{x_i}\varphi_i=0,&x_i=0,L_i,\\
\varphi_i=0,&x_j=0,L_j,\quad j\ne i.
\end{cases}
\]
One can solve these equations by separation of variables. Let $\varphi_1(x_1,x_2,x_3)
=c_1X_1(x_1)\allowbreak X_2(x_2)X_3(x_3)$. Substitution into $-\Delta\varphi_1=\kappa\varphi_1$ gives
\[
-\frac{X_1''}{X_1}-\frac{X_2''}{X_2}-\frac{X_3''}{X_3}=\kappa.
\]
The boundary conditions yield $X_1(x)=\cos(k_1x)$, $X_2(x)=\sin(k_2x)$, and $X_3(x)=\sin(k_3x)$, where $k_i:=n_i\pi/L_i$, $n_1\in\N_0$, and $n_2,n_3\in\N$.
The equations for $\varphi_2$ and $\varphi_3$ are solved similarly. Let $\boldsymbol k:=(k_1,k_2,k_3)$ and $\boldsymbol c:=(c_1,c_2,c_3)^\top$ satisfy $\boldsymbol k\cdot\boldsymbol c=0$. Then $\boldsymbol\varphi$ satisfies~\eqref{em:eq:weak-eigenproblem}; in particular,
\[
\nabla\cdot\boldsymbol\varphi
=-(\boldsymbol k\cdot\boldsymbol c)\prod_{i=1}^3\sin(k_ix_i)=0,\qquad
-\Delta\boldsymbol\varphi=\kappa\boldsymbol\varphi,\qquad
\kappa=\kappa_{\boldsymbol n}:=\pi^2\sum_{i=1}^3\frac{n_i^2}{L_i^2}.
\]
Thus it remains to solve the linear system $\boldsymbol k\cdot\boldsymbol c=0$ to obtain explicit solutions of~\eqref{em:eq:weak-eigenproblem}.
Since $\boldsymbol\varphi\ne\boldsymbol0$, we need only consider two cases: all $n_1,n_2,n_3$ are positive, or exactly one of them is zero.
Define
$\mathscr A:=\{\boldsymbol n=(n_1,n_2,n_3)\in\N_0^3:d_{\boldsymbol n}\ge2\}$,
where $d_{\boldsymbol n}:=\#\{i\in\{1,2,3\}:n_i>0\}$.
For any $\boldsymbol n\in\mathscr A$ with $d_{\boldsymbol n}=3$, choose two mutually orthogonal unit vectors:
\[
\boldsymbol c_{\boldsymbol n,1}
=\frac{(-k_2,k_1,0)^\top}{\sqrt{k_1^2+k_2^2}},\qquad
\boldsymbol c_{\boldsymbol n,2}
=\frac{(-k_1k_3,-k_2k_3,k_1^2+k_2^2)^\top}
{\sqrt{k_1^2+k_2^2}\sqrt{k_1^2+k_2^2+k_3^2}}.
\]
For $d_{\boldsymbol n}=2$, let $r$ be the unique index with $n_r=0$ and take $\boldsymbol c_{\boldsymbol n,1}=\boldsymbol e_r$, the $r$th coordinate unit vector.
Normalize the eigenfunctions by setting
\[
\gamma_{\boldsymbol n}:=
\begin{cases}
\displaystyle\sqrt{\frac8{L_1L_2L_3}},&d_{\boldsymbol n}=3,\\[2mm]
\displaystyle\frac2{\sqrt{L_1L_2L_3}},&d_{\boldsymbol n}=2,
\end{cases}
\qquad\boldsymbol n\in\mathscr A.
\]
For $\boldsymbol n\in\mathscr A$ and $1\le\nu\le d_{\boldsymbol n}-1$, set
$\boldsymbol c_{\boldsymbol n,\nu}:=(c_{\boldsymbol n,\nu,1},c_{\boldsymbol n,\nu,2},c_{\boldsymbol n,\nu,3})^\top$ and define
\begin{equation}\label{em:eq:box-mode}
\boldsymbol\varphi_{\boldsymbol n,\nu}(\boldsymbol x)
:=\gamma_{\boldsymbol n}
\begin{pmatrix}
c_{\boldsymbol n,\nu,1}\cos(k_1x_1)\sin(k_2x_2)\sin(k_3x_3)\\
c_{\boldsymbol n,\nu,2}\sin(k_1x_1)\cos(k_2x_2)\sin(k_3x_3)\\
c_{\boldsymbol n,\nu,3}\sin(k_1x_1)\sin(k_2x_2)\cos(k_3x_3)
\end{pmatrix},\quad \boldsymbol x:=(x_1,x_2,x_3)\in\Omega .
\end{equation}
Then $\boldsymbol\varphi_{\boldsymbol n,\nu}$ satisfies~\eqref{em:eq:weak-eigenproblem} with eigenvalue $\kappa_{\boldsymbol n}$.
Arrange the distinct values in $\{\kappa_{\boldsymbol n}:\boldsymbol n\in\mathscr A\}$ as $\{\kappa_j\}_{j\ge1}$ in increasing order.
It is readily verified that $\{\boldsymbol\varphi_{\boldsymbol n,\nu}:\boldsymbol n\in\mathscr A,\ 1\le\nu\le d_{\boldsymbol n}-1\}$ is a complete orthonormal basis of $\mathbb H$.
Consequently,
$E_j=\operatorname{span}\{\boldsymbol\varphi_{\boldsymbol n,\nu}:\kappa_{\boldsymbol n}=\kappa_j,\ 1\le\nu\le d_{\boldsymbol n}-1\}$ and $\lambda_j=1+a_{\rm em}\kappa_j$.

{
\paragraph{Regularity of the electric displacement.}
For the Cole--Cole Maxwell equations, \cite[Theorems~2.2, 3.1--3.2]{KongShenXiao2027} established low-order temporal H\"older regularity for the electric, polarization, and magnetic fields and obtained fractional-power series representations for fixed spatial spectral modes. We now derive estimates for time derivatives of arbitrary order, subject to the regularity of the initial data, directly for the electric displacement equation~\eqref{em:eq:pvide} in the corresponding Hilbert scale.
\begin{theorem}[High-order regularity of the Cole--Cole Maxwell equation]\label{em:thm:cole-cole-regularity}
Consider the electric displacement equation~\eqref{em:eq:pvide}. For $r\ge0$, take
\[
 \HH_r=D((\mathcal I+\mathcal A_{\mathbb H})^{r/2}),\qquad
 \|\boldsymbol z\|_{\HH_r}=\|(\mathcal I+\mathcal A_{\mathbb H})^{r/2}\boldsymbol z\|_{L^2(\Omega)}.
\]
Let $q\ge1$ be an integer and suppose $(\boldsymbol D_0,\boldsymbol D_1)\in\HH_q\times\HH_{q-1}$.
Set $\mathcal D_q=\|\boldsymbol D_0\|_{\HH_q}+\|\boldsymbol D_1\|_{\HH_{q-1}}$.

\textup{(i)} The equation has a unique weak solution $\boldsymbol D$, whose original energy~\eqref{wp:eq:original-energy} is nonincreasing, and
\[
 \boldsymbol D\in C([0,T];\HH_q)\cap C^1([0,T];\HH_{q-1}),\qquad
 \sup_{0\le t\le T}(\|\boldsymbol D(t)\|_{\HH_q}+\|\boldsymbol D'(t)\|_{\HH_{q-1}})\le C\mathcal D_q.
\]
\textup{(ii)} If, in addition, $q\ge2$, then $\boldsymbol D$ is the unique strong solution and
\[
 \boldsymbol D^{(j)}\in\begin{cases}
 C([0,T];\HH_{q-j}),&j=0,1,2,\\
 C((0,T];\HH_{q-j}),&3\le j\le q.
 \end{cases}
\]
For $j=0,1,2$, we have $\sup_{0\le t\le T}\|\partial_t^j\boldsymbol D(t)\|_{\HH_{q-j}}\le C_{q,T}\mathcal D_q$, and
\begin{equation}\label{em:eq:high-result}
\|\partial_t^j\boldsymbol D(t)\|_{\HH_{q-j}}
\le C_{q,T}\bigl(\|\boldsymbol D_0\|_{\HH_q}
+\|\boldsymbol D_1\|_{\HH_{q-1}}\bigr)t^{2+\beta-j},\qquad
3\le j\le q,\quad0<t\le T.
\end{equation}
The constants are independent of $t$ and the initial data.
\end{theorem}
}

\section*{Statements and Declarations}
\noindent\textbf{Funding.} This work was supported by the National Natural Science Foundation of China (12571424), and the Shenzhen Science and Technology Program (RCJC20210609103755110,\allowbreak{} JCYJ20240813104914020).

\noindent\textbf{Competing interests.} The authors declare that they do not have any conflict of interest.

\noindent\textbf{Author contributions.} Z. Zhong wrote the main manuscript text. H. Liang reviewed the manuscript.

\noindent\textbf{Data availability.} Not applicable.

\bibliographystyle{plain}
\bibliography{PVIDE_Regularity_references}
\end{document}